\documentclass[11pt,a4paper]{article}
\usepackage[T1]{fontenc}
\usepackage{amsmath,amssymb,amsthm,bm}
\usepackage[left=2.3cm,right=2.3cm,top=2.2cm,bottom=2.2cm]{geometry}
\usepackage{microtype}
\usepackage{tikz}
\usetikzlibrary{arrows.meta}
\usepackage{enumitem}
\usepackage{cite}
\usepackage[colorlinks,linkcolor=red,citecolor=blue,urlcolor=blue]{hyperref}

\setlist[enumerate]{label=\textup{(\roman*)},leftmargin=2.1em,topsep=3pt,itemsep=3pt}
\renewcommand{\le}{\leqslant}

\renewcommand{\ge}{\geqslant}

\AtBeginDocument{ 
  \setlength{\abovedisplayskip}{6pt plus 2pt minus 3pt}%
  \setlength{\belowdisplayskip}{6pt plus 2pt minus 3pt}%
  \setlength{\abovedisplayshortskip}{4pt plus 2pt minus 1pt}%
  \setlength{\belowdisplayshortskip}{4pt plus 2pt minus 2pt}%
}

\newtheorem{theorem}{Theorem}[section]
\newtheorem{lemma}[theorem]{Lemma}
\newtheorem{proposition}[theorem]{Proposition}
\newtheorem{corollary}[theorem]{Corollary}
\newtheorem{conjecture}[theorem]{Conjecture}
\newtheorem{example}[theorem]{Example}

\theoremstyle{definition}

\DeclareMathOperator{\width}{width}
\DeclareMathOperator{\Max}{Max}

\newcommand{\A}{\mathcal{A}}
\newcommand{\D}{\mathcal{D}}
\newcommand{\E}{\mathcal{E}}
\newcommand{\F}{\mathcal{F}}
\newcommand{\G}{\mathcal{G}}
\newcommand{\HH}{\mathcal{H}}
\newcommand{\K}{\mathcal{K}}
\newcommand{\down}{{\downarrow}}

\title{Proof of Frankl's conjectures on $k$-Sperner families\\ with bounded unions} 
\author{Yongtao Li\thanks{Yau Mathematical Sciences Center, Tsinghua University, Beijing, China. 
Email: \texttt{ytli0921@hnu.edu.cn} }
\and 
Yongjiang Wu\thanks{Corresponding author. School of Mathematics and Statistics, HNP-LAMA, Central South University,
Changsha 410083, Hunan, China. Email: \texttt{wuyjmath@163.com}} } 
\date{}

\begin{document}
\maketitle

\vspace{-9mm}

\begin{abstract}
A family $\mathcal F\subseteq 2^{[n]}$ is $k$-Sperner if it contains
no chain of $k+1$ members, and $s$-union if $|A\cup B|\le s$ for all
$A,B\in\mathcal F$. The maximum size of a family with both properties
is given by the $k$-Sperner theorem of Erd\H{o}s when $s\ge n$ and
by Katona's union theorem when $k>s$. For $k=1$ and $s<n$, Milner 
[\emph{J. London Math. Soc. 43 (1968)}]
proved that the maximum is $\binom{n}{r}$, where $r=\lfloor s/2\rfloor$.
Frankl [\emph{European J. Combin. 93 (2021)}] proposed two conjectures for the general problem, one for each
parity of $s$. Balogh, Linz and Patk\'os 
[\emph{Combin. Theory 3 (2023)}] proved the even case when
$n-s$ and $k$ are fixed and $n$ is sufficiently large. Using paired compressions and a matching argument, we prove
the conjectured bounds for all $n>s$ and $2\le k\le r$. Let $b=r-k+1$.
For $s=2r$, the unique extremal family consists of all subsets of
$[n]$ of sizes $b,\ldots,r$. For $s=2r+1$, the maximum size is
$\sum_{j=b}^{r}\binom{n}{j}
+\max_{\mathcal G}\bigl(|\mathcal G|-|\Delta_b\mathcal G|\bigr)$,
where $\mathcal G$ ranges over intersecting families of $(r+1)$-subsets
of $[n]$ and $\Delta_b\mathcal G$ consists of all $b$-sets contained
in members of $\mathcal G$. As an application of our method, we show
a short proof of Kleitman's conjecture, 
studied by Balogh and Wagner [\emph{Adv. Math. 330 (2018)}] and 
solved by Samotij [\emph{Trans. Amer. Math. Soc. 371 (2019)}], on the minimum number
of $k$-chains in a family of given size.
\end{abstract}



%======================================================================
\section{Introduction}\label{sec-1}

Let $[n]=\{1,\ldots,n\}$ be the underlying set, and let $L_j=\binom{[n]}{j}$ be the family of
all $j$-element subsets of $[n]$, the $j$th \emph{level} of the Boolean
lattice $2^{[n]}$. A family $\F\subseteq 2^{[n]}$ is \emph{$k$-Sperner} if
it contains no chain $A_0\subsetneq A_1\subsetneq\cdots\subsetneq A_k$ of
$k+1$ members. In particular, the $1$-Sperner families are exactly the
\emph{antichains}. In 1928, Sperner determined the maximum size of an antichain
in $2^{[n]}$.

\begin{theorem}[Sperner~\cite{S1928}]\label{thm-1.1}
If $\F\subseteq 2^{[n]}$ is an antichain, then
\[
 |\F|\le\binom{n}{\lfloor n/2\rfloor}.
\]
Equality holds if and only if
$\F=L_{\lfloor n/2\rfloor}$ or $\F=L_{\lceil n/2\rceil}$.
\end{theorem}

In 1945, Erd\H{o}s~\cite{E1945} extended Theorem~\ref{thm-1.1} to
$k$-Sperner families. He showed that the union of the $k$ largest levels
is a largest $k$-Sperner family. Both results follow from the LYM
inequality~\cite{E1997,L1966}, because a $k$-Sperner family meets every
maximal chain of $2^{[n]}$ in at most $k$ sets. They also follow from Sperner's shadow lemma and from Katona's circle
method; see~\cite{FT2018,F2021b}. 
Another proof uses the symmetric chain
decomposition of $2^{[n]}$ due to de Bruijn, Tengbergen and Kruyswijk;
see, e.g.,~\cite{E1997}. 
The middle levels also arise in the supersaturation problem
for chains. A \emph{$k$-chain} is a chain with $k$ members. 
Kleitman~\cite{K1968} conjectured that the number
of $k$-chains of a family of given size is minimized by
filling the levels one at a time, starting with those closest
to the middle,  and he proved the case $k=2$. 
Following partial results of Das, Gan and Sudakov~\cite{DGS2015},
and of Balogh and Wagner~\cite{BW2018}, 
Samotij~\cite{S2019} solved the
conjecture in full.  We shall present a short new proof
in Section~\ref{sec-kleitman}.

\smallskip  
A second classical line of research restricts unions or intersections. A
family $\F$ is \emph{$s$-union} if $|A\cup B|\le s$ for all $A,B\in\F$.
Write $A^c=[n]\setminus A$ for the complement of a set $A$. Since
$|A^c\cap B^c|=n-|A\cup B|$, complementation turns $s$-union families into
$(n-s)$-intersecting families, that is,
families in which every two members share at least $n-s$ elements. A
$1$-intersecting family is simply called \emph{intersecting}. In 1964,
Katona~\cite{K1964} determined the maximum size of an $s$-union family in
$2^{[n]}$ for every $s<n$. His extremal families are built from the
\emph{Hamming ball} $\K_r=L_0\cup L_1\cup\cdots\cup L_r$.

\begin{theorem}[Katona~\cite{K1964}]\label{thm-1.2}
Let $1\le s<n$ and $r=\lfloor s/2\rfloor$. If $\F\subseteq 2^{[n]}$ is an
$s$-union family, then the following statements hold.
\begin{enumerate}
\item If $s=2r$, then $|\F|\le\sum_{j=0}^{r}\binom{n}{j}$. For
      $s\le n-2$, equality holds if and only if $\F=\K_r$.
\item If $s=2r+1$, then
      $|\F|\le\sum_{j=0}^{r}\binom{n}{j}+\binom{n-1}{r}$. For
      $s\le n-2$, equality holds if and only if
      $\F=\K_r\cup\{A\in L_{r+1}:y\in A\}$ for some $y\in[n]$.
\end{enumerate}
\end{theorem}

We call Theorem~\ref{thm-1.2} the \emph{Katona $s$-union theorem}.
Other proofs of Theorem~\ref{thm-1.2} can be found
in~\cite{AK1999,AK2005,W1977,FT2018}. The bound in part~(ii) implies the
Erd\H{o}s--Ko--Rado bound~\cite{EKR1961} for intersecting families of
$(r+1)$-sets. Indeed, let $n\ge 2r+2$, and let $\G\subseteq L_{r+1}$ be
intersecting. Then $\K_r\cup\G$ is $(2r+1)$-union, so part~(ii) gives
$|\G|\le\binom{n-1}{r}$. The condition $s\le n-2$ cannot be dropped from the equality cases. For
$s=n-1$, complementation turns $s$-union families into intersecting
families. Every maximal intersecting family in $2^{[n]}$ has $2^{n-1}$
members, so this case has many extremal families.

\smallskip  
 Kleitman's diameter theorem~\cite{K1966} extends the bounds
of Theorem~\ref{thm-1.2} to families $\F\subseteq 2^{[n]}$
satisfying $|A\triangle B|\le s$ for all $A,B\in\F$. 
Huang, Klurman and
Pohoata~\cite{HKP2020} gave an algebraic proof of this theorem, and its
stability is studied in~\cite{Fra2017cpc,GLX2023,WLFLY2027}. 
Stability results for Theorem \ref{thm-1.2} are established in~\cite{F2017,LW2024,WFL2025}. Wu
et~al.~\cite{WLWF2026} extended Theorem \ref{thm-1.2} in its
intersecting form to several pairwise cross $t$-intersecting families.
Related problems for intersection-union
families~\cite{FW2026b,WLFL2026,CFW2026} have also been studied extensively.
Recently, Frankl and Wang~\cite{FW2026} proved sharp upper bounds on the
number of members of size greater than $r$, and on the number of members of
size at least $r$ in a $2r$-union family. Their bound shows how far
such a family can leave the Hamming ball $\K_r$.

\smallskip  
Note that the chain condition (being $k$-Sperner) and the union condition (being
$s$-union) pull in opposite directions. 
The chain condition favors sets near the middle level, as the Erd\H{o}s $k$-Sperner theorem shows. The union condition confines the family to a neighborhood
of the Hamming ball $\K_{\lfloor s/2\rfloor}$ as in Theorem \ref{thm-1.2}. 
In 1968, Milner~\cite{M1968} first resolved
this tension for antichains.

\begin{theorem}[Milner~\cite{M1968}]\label{thm-1.3}
Let $1\le s<n$. If $\F\subseteq 2^{[n]}$ is an $s$-union antichain, then
\[
 |\F|\le\binom{n}{\lfloor s/2\rfloor}.
\]
\end{theorem}

Katona~\cite{K1998} and Scott~\cite{S1999} gave simple proofs of this
theorem. 
As  Frankl pointed out in~\cite{F2021}, the original proof of Milner shows that  
$L_{\lfloor s/2\rfloor}$ is the unique
extremal family for even $s$. For odd $s=2r+1$, there is only one more
extremal family up to the choice of a $(2r+1)$-set
$Y\subseteq[n]$~\cite{F1976,F2021}. It consists of all $(r+1)$-subsets of
$Y$ together with all $r$-sets not contained in $Y$. This family is a $(2r+1)$-union antichain
with $\binom{n}{r}+\binom{2r+1}{r+1}-\binom{2r+1}{r}=\binom{n}{r}$
members. 

\smallskip 
In 2021, Frankl~\cite{F2021} asked for the maximum size of an $s$-union
$k$-Sperner family in general. 
We point out that this question contains three classical results of 
Erd\H{o}s, Katona and Milner as special cases. Indeed, the theorem of Erd\H{o}s on $k$-Sperner families is the case $s\ge n$, in which every family is $s$-union. 
The Katona $s$-union theorem
(Theorem~\ref{thm-1.2}) is the case $k> s$, in which every $s$-union
family is $k$-Sperner, because its members have at most $s$ elements. 
Milner's theorem (Theorem~\ref{thm-1.3}) is the case $k=1$. 
 For $k\ge 2$, the case
$s=n-1$ was the first to be settled. Complementation turns $(n-1)$-union families
into intersecting families and preserves the chain condition. In 1990,
Frankl~\cite{F1990} determined all largest intersecting $k$-Sperner
families by means of canonical antichains on the circle.
Gerbner~\cite{G2013} and Gerbner, Methuku and Tompkins~\cite{GMT2017}
later gave other proofs.

\smallskip  
For even $s=2r$, a natural candidate is the union of the top $k$ levels
$L_{r-k+1},\ldots,L_r$ of the Hamming ball $\K_r$. Frankl~\cite{F2021} conjectured
that this family is optimal.

\begin{conjecture}[Frankl~\cite{F2021}]\label{conj-1.4}
Let $k\ge 1$ and $1\le r<n/2$. If $\F\subseteq 2^{[n]}$ is a $2r$-union
$k$-Sperner family, then
$
 |\F|\le\sum_{j=r-k+1}^{r}\binom{n}{j},
$ 
where $\binom{n}{j}=0$ for $j<0$.
\end{conjecture}

The case $k=1$ of Conjecture~\ref{conj-1.4} is the case $s=2r$ of
Theorem~\ref{thm-1.3}. For $k\ge r+1$, 
the right-hand side equals $|\K_r|$, so the conjecture follows
from Theorem~\ref{thm-1.2}(i). Hence, it is sufficient to consider Conjecture~\ref{conj-1.4} in the range
$2\le k\le r$. This range remains open over the past years. 

\smallskip 
For odd $s=2r+1$, 
the Frankl problem seems more complicated. As we show below, the
top $k$ levels of $\K_r$ are no longer optimal when $k\ge 2$. Let
$1\le k\le r$, and put
$b=r-k+1$. For a family $\G\subseteq L_{r+1}$ and an integer
$0\le j\le r+1$, the \emph{$j$-shadow} $\Delta_j\G$ is defined to be the family of all
$j$-sets contained in at least one member of $\G$, that is, $\Delta_j\G=\{S: |S|=j, S\subseteq G~\text{for some $G\in \G$}\}$.  

\begin{example}[Frankl~\cite{F2021}] \label{exam-1.5}
For every intersecting family $\G\subseteq L_{r+1}$, the family
\begin{equation}\label{eq-1.1}
\F=\G\cup L_r \cup \cdots \cup L_{b+1} \cup\bigl(L_b\setminus\Delta_b\G\bigr)
\end{equation}
is $(2r+1)$-union and $k$-Sperner, and its size is
$\sum_{j=b}^{r}\binom{n}{j}+|\G|-|\Delta_b\G|$.
\end{example}

We now verify the properties stated in Example~\ref{exam-1.5}.
First, any two members of $\G$ intersect, so their union
has at most $2r+1$ elements. Every other pair of members
of~\eqref{eq-1.1} contains a set with at most $r$ elements, so its union
also has at most $2r+1$ elements. Second, the $k$-Sperner property of $\F$ holds for
every family $\G\subseteq L_{r+1}$, intersecting or not. Indeed, the
members of~\eqref{eq-1.1} lie in the $k+1$ levels $b,b+1,\ldots,r+1$, so
a chain of $k+1$ members contains exactly one set from each of these
levels. Its top member lies in $\G$, and its bottom member is a $b$-set
contained in the top member. Hence, the bottom member lies in
$\Delta_b\G$, which the definition~\eqref{eq-1.1} excludes.

\smallskip 
Now let $k\ge 2$, and let $\G=\binom{X}{r+1}$ consist of the
$(r+1)$-subsets of a fixed $(2r+1)$-set $X\subseteq[n]$. Then $\G$ is
intersecting, $|\G|=\binom{2r+1}{r+1}$ and $|\Delta_b\G|=\binom{2r+1}{b}$.
Since $b=r-k+1<r$, we obtain
$|\Delta_b\G|<\binom{2r+1}{r}=\binom{2r+1}{r+1}=|\G|$. Hence, the
family~\eqref{eq-1.1} is larger than the union of the top $k$ levels of
$\K_r$. This motivates the definition 
\begin{equation}\label{eq-1.2}
 g(n,r,k) :=
 \max_{\substack{\G\subseteq L_{r+1}\\ \G\text{ is intersecting}}}
 \bigl(|\G|-|\Delta_b\G|\bigr).
\end{equation}
Frankl \cite{F2021} conjectured that the family~\eqref{eq-1.1} is optimal when $\G$
attains this maximum.

\begin{conjecture}[Frankl~\cite{F2021}]\label{conj-1.6}
Let $2\le k<r$ and $n>2r+1$. If $\F\subseteq 2^{[n]}$ is a
$(2r+1)$-union $k$-Sperner family, then
$
 |\F|\le g(n,r,k) + \sum_{j=r-k+1}^{r}\binom{n}{j}.
$ 
\end{conjecture}

Frankl~\cite{F2021} proved Conjecture~\ref{conj-1.4} for $n>r(r+3)$, and
also for $k=2$ and $n\ge 3r+1$. He proved Conjecture~\ref{conj-1.6} for
$k=2$ and $n\ge r^2+4r+1$, and he outlined an extension to $k\ge 3$ in
the same range. In 2023, Balogh, Linz and Patk\'os~\cite[Conjectures~1.7 and~3.2]{BLP2023} restated both
conjectures in the intersection formulation. They proved
Conjecture~\ref{conj-1.4}, together with the uniqueness of the extremal
family, for fixed $t=n-s$ and $k$ and all sufficiently large $n$. Their
proof compresses the family into a band of
levels~\cite[Lemmas~2.3 and 2.6]{BLP2023} and then applies a weighted form of
Katona's circle method~\cite{K1972}. However, 
all these results require $n$ to be
sufficiently large in terms of $r$ or $t$. In the odd case, Balogh, Linz
and Patk\'os~\cite{BLP2023} also conjectured an explicit
extremal family for large $n$. Yang and Zhang~\cite{YZ2026} recently
disproved this conjecture, so the shape of the extremal families of 
the odd case stated in Conjecture \ref{conj-1.6} is unclear.

\smallskip 
In this paper, we prove Conjectures~\ref{conj-1.4} and~\ref{conj-1.6} for
all $2\le k\le r$ and all $n>s$. This removes every condition on $n$,
because for $n\le s$ every family is $s$-union and the theorem of
Erd\H{o}s applies. Together with the reduction after
Conjecture~\ref{conj-1.4}, this settles both conjectures in full. For odd
$s$, our result also covers the case $k=r$, which
Conjecture~\ref{conj-1.6} excludes. We highlight three features of our
results. First, the even case has a unique extremal family for every
$n>s$. This includes the boundary case $n=s+1$, where the Katona $s$-union
theorem has many extremal families. Second, we settle the odd case by an
exact reduction. The maximum equals the total size of the levels
$b,\ldots,r$ plus the optimum of a uniform problem on intersecting
families of $(r+1)$-sets and their shadows $k$ levels below
(Theorem~\ref{thm-1.8}). Third, this uniform problem
exhibits a transition between two classical extremal configurations. Its
extremal families are those of Katona's intersecting shadow theorem for
$n=s+1$, and those of the Erd\H{o}s--Ko--Rado theorem for $k=r$ and
$n\ge s+2$ (Theorem~\ref{thm-1.10}).

\subsection{Main results}\label{sec-1.1}

Our first result proves Conjecture~\ref{conj-1.4} and determines the
extremal family.

\begin{theorem}\label{thm-1.7}
Let $2\le k\le r$ and $n>2r$. If $\F\subseteq 2^{[n]}$ is a $2r$-union
$k$-Sperner family, then
\[
 |\F|\le\sum_{j=r-k+1}^{r}\binom{n}{j}.
\]
Equality holds if and only if $\F=L_{r-k+1}\cup\cdots\cup L_r$.
\end{theorem}

Our second result proves Conjecture~\ref{conj-1.6} and shows that the
family~\eqref{eq-1.1} attains its bound.

\begin{theorem}\label{thm-1.8}
Let $2\le k\le r$, $n>2r+1$, and $b=r-k+1$. The maximum size of a
$(2r+1)$-union $k$-Sperner family in $2^{[n]}$ is
\[ g(n,r,k) + 
 \sum_{j=b}^{r}\binom{n}{j}.
\]
Moreover, for every family $\G$ attaining the maximum in~\eqref{eq-1.2},
the family~\eqref{eq-1.1} attains this maximum.
\end{theorem}

The odd case differs from the even case in an essential way. By
Proposition~\ref{prop-4.2} with $\HH=\varnothing$, every $k$-Sperner
family contained in $\K_r$ has at most $\sum_{j=b}^{r}\binom{n}{j}$
members. The family $\G=\binom{X}{r+1}$ above shows that $g(n,r,k)>0$.
Hence, every extremal family for $s=2r+1$ contains a set with more than
$r$ elements. For $s=2r$, in contrast, the extremal family lies in the
Hamming ball $\K_r$.

\smallskip 
The intersection formulation is common in the
literature~\cite{K1964,BLP2023,F1990}. Recall that a family $\F$ is called 
$t$-intersecting if every two of its members share at least $t$
elements. For a family $\A$ of sets
with at most $j$ elements, let $\nabla_j\A$ be the family of all $j$-sets
containing a member of $\A$. In this formulation, Theorems~\ref{thm-1.7}
and~\ref{thm-1.8} have the following equivalent form.

\begin{corollary}\label{cor-1.9}
Let $1\le t<n$ and $2\le k\le\lfloor(n-t)/2\rfloor$, and put
$q=\lfloor(n+t)/2\rfloor$. Let $\F\subseteq 2^{[n]}$ be a
$t$-intersecting $k$-Sperner family. Then the following statements hold.
\begin{enumerate}
\item If $n+t$ is even, then $|\F|\le\sum_{i=0}^{k-1}\binom{n}{q+i}$.
      Equality holds if and only if $\F=L_q\cup\cdots\cup L_{q+k-1}$.
\item If $n+t$ is odd, then
\[
 |\F|\le\sum_{i=1}^{k}\binom{n}{q+i}
 +\max_{\substack{\A\subseteq L_q\\ \A\text{ is $t$-intersecting}}}
       \bigl(|\A|-|\nabla_{q+k}\A|\bigr),
\]
and this bound is best possible.
\end{enumerate}
\end{corollary}

\begin{proof}
Let $r=\lfloor(n-t)/2\rfloor$ and $b=r-k+1$. The family
$\F^c:=\{A^c:A\in\F\}$ is $(n-t)$-union and $k$-Sperner, and
$|\F^c|=|\F|$. If $n+t$ is even, then $n-t=2r$ and $q=n-r$.
Complementation maps the levels $b,\ldots,r$ onto the levels
$q+k-1,\ldots,q$, so part~(i) follows from Theorem~\ref{thm-1.7}. If $n+t$
is odd, then $n-t=2r+1$ and $q=n-r-1$. For $A,B\in L_{r+1}$, we have
\[
 |A^c\cap B^c|=n-2(r+1)+|A\cap B|=t-1+|A\cap B|.
\]
Hence, a family $\G\subseteq L_{r+1}$ is intersecting if and only if the
family $\{A^c:A\in\G\}\subseteq L_q$ is $t$-intersecting. Since $n-b=q+k$,
complementation maps $\Delta_b\G$ onto $\nabla_{q+k}\{A^c:A\in\G\}$, and
it maps the levels $b,\ldots,r$ onto the levels $q+k,\ldots,q+1$. Thus, 
part~(ii) follows from Theorem~\ref{thm-1.8}.
\end{proof}

\subsection{The odd case and deep intersecting shadows}\label{sec-1.2}

Theorem~\ref{thm-1.8} turns a non-uniform problem with a chain condition
into a uniform problem on intersecting families and their shadows.
Katona's intersecting shadow theorem~\cite{K1964} implies that every
intersecting family $\G\subseteq L_{r+1}$ satisfies
$|\Delta_r\G|\ge|\G|$, and equality holds for the family $\binom{X}{r+1}$ of
all $(r+1)$-subsets of a $(2r+1)$-set $X$. Hence, $g(n,r,1)=0$. Since the
proofs of Theorems~\ref{thm-1.7} and~\ref{thm-1.8} also work for $k=1$,
they recover Theorem~\ref{thm-1.3} for every $s\ge 2$. The case $s=1$ is
trivial, since a $1$-union antichain has at most one member. With $k=1$
and $\G=\binom{X}{r+1}$, the family~\eqref{eq-1.1} is exactly the second
extremal family described after Theorem~\ref{thm-1.3}. For $k\ge 2$, the
shadow in~\eqref{eq-1.2} lies $k$ levels below $\G$, and Katona's
intersecting shadow theorem no longer determines $g(n,r,k)$. The family
$\binom{X}{r+1}$ now has  fewer $b$-subsets than members. The odd case
of Frankl's problem is a deep version of Katona's intersecting
shadow theorem: how much smaller than an intersecting family can its
shadow $k$ levels below be? We call this question the \emph{deep
intersecting shadow problem}. It belongs to the active study of shadows
of intersecting families. For example, Frankl and Wang studied the unique
shadow~\cite{FW2024} and the shadow degree~\cite{FW2025a} of such
families.

\smallskip 
Two configurations compete in this problem. The family $\binom{X}{r+1}$
with $|X|=2r+1$ attains equality in Katona's intersecting shadow theorem,
so its $r$-shadow is as small as possible relative to its size. The full star $\{A\in L_{r+1}:x\in A\}$ is a
largest intersecting family by the Erd\H{o}s--Ko--Rado
theorem~\cite{EKR1961}. Our next result shows that each of them is optimal
at one end of the parameter range.

\begin{theorem}\label{thm-1.10}
Let $2\le k\le r$ and $b=r-k+1$.
\begin{enumerate}
\item Let $n=2r+2$. Then
      $g(2r+2,r,k)=\binom{2r+1}{r+1}-\binom{2r+1}{b}$. Moreover, a family
      attains the maximum in~\eqref{eq-1.2} if and only if it consists of
      all $(r+1)$-subsets of a $(2r+1)$-set.
\item Let $k=r$ and $n\ge 2r+3$. Then $g(n,r,r)=\binom{n-1}{r}-n$.
      Moreover, a family attains the maximum in~\eqref{eq-1.2} if and only
      if it is a full star $\{A\in L_{r+1}:x\in A\}$ for some $x\in[n]$.
\end{enumerate}
\end{theorem}

Together with Theorem~\ref{thm-1.8}, part~(ii) shows that the maximum size
of a $(2r+1)$-union $r$-Sperner family in $2^{[n]}$ with $n\ge 2r+3$ is
$\sum_{j=2}^{r}\binom{n}{j}+\binom{n-1}{r}$. This maximum is attained by
$L_2\cup\cdots\cup L_r$ together with a full star in $L_{r+1}$. Comparing
parts~(i) and~(ii) for $k=r$, we see that the maximizer of~\eqref{eq-1.2}
jumps from the extremal configuration of Katona's intersecting shadow
theorem to that of the Erd\H{o}s--Ko--Rado theorem as $n$ passes from
$2r+2$ to $2r+3$.

\smallskip 
Theorem~\ref{thm-1.10} leaves open the range $2\le k<r$ and
$n\ge 2r+3$. Put $t=n-s=n-2r-1$. Balogh, Linz and
Patk\'os~\cite[Section~3]{BLP2023} described two candidates for the
largest $t$-intersecting $k$-Sperner families when $n+t$ is odd. After
complementation, they are the families~\eqref{eq-1.1} with $\G$ a full star
and with $\G=\binom{X}{r+1}$ for a $(2r+1)$-set $X$, respectively. They
observed by computer that the first candidate is optimal for some small
values of $n$, $t$ and $k$. They also conjectured that the second
candidate is optimal when $t$ and $k$ are fixed and $n$ is sufficiently
large~\cite{BLP2023}. Yang and Zhang~\cite{YZ2026}
disproved this conjecture whenever $(t-1)(k-1)\ge 2$. In the union
formulation, their family is~\eqref{eq-1.1} with $\G$ consisting of all
$(r+1)$-sets that meet a fixed $(t+2)$-set in at most one element. This
$\G$ gives a larger value of $|\G|-|\Delta_b\G|$ than $\binom{X}{r+1}$.
A general formula for $g(n,r,k)$ in the range $2\le k<r$ and $n\ge 2r+3$
remains an open problem.

\subsection{Proof overview and organization}\label{sec-1.3}

For a family $\D\subseteq 2^{[n]}$ and an integer $k\ge 1$, let
$w_k(\D)$ denote the largest size of a $k$-Sperner subfamily of $\D$.
Let $\F$ be an $s$-union $k$-Sperner family. The family of all subsets of
members of $\F$ contains $\F$, and it is again $s$-union. Hence, it
suffices to bound
$w_k(\D)$ for $s$-union \emph{downsets} $\D$, that is, for $s$-union
families closed under taking subsets. The proof has to
overcome two difficulties. First, compressions are the natural tool for
the union condition, since they push an $s$-union downset toward a
Hamming ball. However, a compression need not preserve the chain
condition, and a downset is far from being $k$-Sperner. Second, in the odd
case, the union condition allows an intersecting family
$\HH\subseteq L_{r+1}$ on top of $\K_r$, and the chain condition sees
$\HH$ only through the shadows of its subfamilies $k$ levels below. A
weighted count of levels, as in the LYM inequality, cannot detect these
shadows. We develop a
compression--matching framework that overcomes both difficulties. The
chain condition enters this framework only through the following two
ingredients.

\smallskip 
We show that a paired compression of a downset never decreases $w_k$
(Lemma~\ref{lem-3.1}), although it need not preserve any particular
$k$-Sperner family. The key is the identity
$w_k(\D)=\width(\D\times[k])$, where $\width(\D\times[k])$ is the largest
size of an antichain in the product poset $\D\times[k]$. This identity
underlies Saks's proof~\cite{S1979} of the Greene--Kleitman
theorem~\cite{GK1976}, and it turns the chain condition into an antichain
condition. In the product poset, a largest antichain consists of the
maximal elements of a downset, and a paired compression keeps the size of
this downset without enlarging its shadow. We thereby establish a
reduction principle for every hereditary constraint that suitable paired
compressions preserve (Theorem~\ref{thm-3.2}). It reduces the
$k$-Sperner problem under such a constraint to the evaluation of $w_k$ on
a smaller class of downsets. For the union condition, a minimal distance
argument provides the required compressions (Lemma~\ref{lem-3.3}), and
the smaller class consists of the \emph{full} $s$-union downsets. A full
downset consists of a Hamming ball and part of the next level.
Consequently, the full $s$-union downsets lie in $\K_r$ when $s=2r$, and
in $\K_r\cup\HH$ with
an intersecting family $\HH\subseteq L_{r+1}$ when $s=2r+1$.

\smallskip 
For every
family $\HH\subseteq L_{r+1}$, we prove that
\[
 w_k(\K_r\cup\HH)=\sum_{j=b}^{r}\binom{n}{j}+|\HH|-\nu,
\]
where $b=r-k+1$ and $\nu$ is the size of a maximum matching between $\HH$
and $L_b$ in the inclusion graph (Proposition~\ref{prop-4.2}). Mirsky's
partition~\cite{M1971} and Lubell's argument~\cite{L1966} first push a
largest $k$-Sperner subfamily into the levels $b,b+1,\ldots,r+1$
(Lemma~\ref{lem-4.1}). The disjoint chains theorem of Lehman and
Ron~\cite{LR2001} turns a maximum matching into $\nu$ disjoint saturated
chains of $k+1$ sets. These chains join the matched $b$-sets to the
matched members of $\HH$, but they need not follow the pairs of the
matching. A $k$-Sperner family misses at least one member of each chain. 
Finally, the deficiency form of Hall's theorem~\cite{H1935,O1955}
identifies $|\HH|-\nu$ with $\max_{\G\subseteq\HH}(|\G|-|\Delta_b\G|)$,
and this is how the $b$-shadow enters the formulation of Theorem~\ref{thm-1.8}.

\begin{figure}[htbp]
\centering
\resizebox{\linewidth}{!}{%
\begin{tikzpicture}[
  res/.style={draw=black!70, rounded corners=2pt, align=center,
    text width=3.2cm, minimum height=1.05cm, inner sep=3pt,
    font=\small, fill=white},
  main/.style={res, fill=black!10, draw=black!80, text width=3.2cm, line width=0.6pt},
  arr/.style={-{Stealth[length=2.3mm,width=1.7mm]}, black!72,
    line width=0.55pt},
  bus/.style={black!72, line width=0.55pt}]
\node[res]  (L21) at (0,0)        {Monotonicity of $w_k$\\ Lemma~\ref{lem-3.1}};
\node[res]  (T22) at (3.95,0)     {Reduction principle\\ Theorem~\ref{thm-3.2}};
\node[res]  (C24) at (7.9,0)      {Full downsets\\ Corollary~\ref{cor-3.4}};
\node[res]  (L23) at (11.85,0)    {Union compressions\\ Lemma~\ref{lem-3.3}};
\node[main] (T11) at (5.925,-1.6) {Even case\\ \text{Theorem~\ref{thm-1.7}}};
\node[main] (T12) at (9.875,-1.6) {Odd case\\ \text{Theorem~\ref{thm-1.8}}};
\node[main] (T15) at (13.825,-1.6){Extremal cases\\ \text{Theorem~\ref{thm-1.10}}};
\node[res]  (L31) at (3.95,-3.2)  {Pushing up\\ Lemma~\ref{lem-4.1}};
\node[res]  (P32) at (7.9,-3.2)   {Matching formula\\ Proposition~\ref{prop-4.2}};
\node[res]  (R13) at (11.85,-3.2) {Construction\\ Example \ref{exam-1.5}};
\draw[arr] (L21) -- (T22);
\draw[arr] (T22) -- (C24);
\draw[arr] (L23) -- (C24);
\draw[arr] (L31) -- (P32);
\draw[arr] (R13) -- (P32);
\draw[arr] (T12) -- (T15);
\draw[bus] (C24.south) -- ++(0,-0.27) coordinate (cb);
\draw[arr] (cb) -| (T11.north);
\draw[arr] (cb) -| (T12.north);
\draw[bus] (P32.north) -- ++(0,0.27) coordinate (pb);
\draw[arr] (pb) -| (T11.south);
\draw[arr] (pb) -| (T12.south);
\end{tikzpicture}}
\caption{Structure of the proofs of Theorems~\ref{thm-1.7},
\ref{thm-1.8} and~\ref{thm-1.10}.}
\label{fig-1} 
\end{figure}
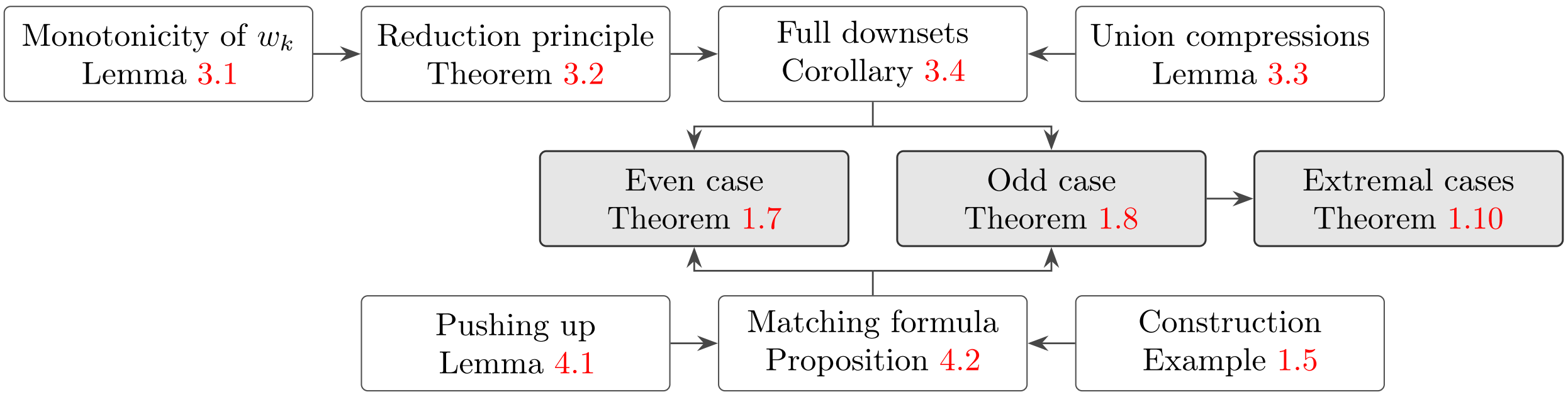

\smallskip 
For the uniqueness in
Theorem~\ref{thm-1.7}, we use
the equality case of Theorem~\ref{thm-1.2}(i) when $n\ge 2r+2$. At the
boundary $n=2r+1$, we pair each member with its complement, and the LYM
inequality forces the resulting $2k$-Sperner family to consist of the $2k$
middle levels. Finally, Theorem~\ref{thm-1.10} follows from Frankl's
classification~\cite{F1990} for $n=2r+2$, and from the
Erd\H{o}s--Ko--Rado and Hilton--Milner theorems for $k=r$.
Figure~\ref{fig-1} shows how these ingredients fit together in our
proofs.

\smallskip 
The arguments of
Frankl~\cite{F1990} and of Balogh, Linz and Patk\'os~\cite{BLP2023} work
with cyclic orders, and they apply to $s=n-1$ and to large $n$,
respectively. Our framework differs from these arguments in three
respects. First, we
compress downsets and track $w_k$, instead of compressing a $k$-Sperner
family into a band of levels. This decouples the union condition from the
chain condition. Second, our argument does not average over cyclic
orders, so it works for every $n>s$. Third, the matching formula is an identity. Consequently,
Theorem~\ref{thm-1.8} is an exact reduction, and it shows that the odd
case is equivalent to the deep intersecting shadow problem.
Moreover, Theorem~\ref{thm-3.2} applies to every hereditary constraint
that suitable paired compressions preserve. Hence, the reduction principle
is also available for constraints on $k$-Sperner families other than the
union condition.

\smallskip 
\noindent\textbf{Organization.} The rest of this paper is organized as follows. 
Section~\ref{sec-2} collects the known
results used in our proofs. Section~\ref{sec-3} develops paired
compressions and proves the reduction principle (Theorem \ref{thm-3.2}). In Section~\ref{sec-4},
we establish the matching formula and deduce Theorems~\ref{thm-1.7}
and~\ref{thm-1.8}. Section~\ref{sec-5} is devoted to the proof of
Theorem~\ref{thm-1.10}. Finally, in
Section~\ref{sec-kleitman}, we give a short proof of Kleitman's $k$-chain conjecture by using paired compressions and a symmetrization
argument. 

%======================================================================
\section{Preliminaries}\label{sec-2}

Besides Theorem~\ref{thm-1.2}, our proofs use some known results. We
state them in the notation of this paper. 
The first one is the LYM inequality for $k$-Sperner
families~\cite{E1997,L1966,FT2018}. 

\begin{theorem}[LYM inequality]\label{thm-2.1}
Let $k\ge 1$. If $\F\subseteq 2^{[n]}$ is a $k$-Sperner family, then
\[
 \sum_{A\in\F}\binom{n}{|A|}^{-1}\le k.
\]
\end{theorem}

A chain $A_0\subsetneq A_1\subsetneq\cdots\subsetneq A_m$ in $2^{[n]}$ is
\emph{saturated} if $|A_i|=|A_0|+i$ for every $i$. Several chains are
\emph{pairwise disjoint} if no set lies on two of them. Lehman and
Ron~\cite{LR2001} showed that, for every matching between two levels, the
two families of matched sets can be joined by pairwise disjoint saturated
chains. These chains need not join the pairs of the matching.

\begin{theorem}[Lehman and Ron~\cite{LR2001}]\label{thm-2.2}
Let $0\le a<c\le n$, and let $\mathcal{B}\subseteq L_a$ and
$\mathcal{U}\subseteq L_c$. Suppose that there is a bijection
$f\colon\mathcal{B}\to\mathcal{U}$ with $B\subseteq f(B)$ for every
$B\in\mathcal{B}$. Then there are $|\mathcal{B}|$ pairwise disjoint
saturated chains, each of which starts at a member of $\mathcal{B}$ and
ends at a member of $\mathcal{U}$.
\end{theorem}

We also need the deficiency form of Hall's theorem~\cite{H1935}, which is
due to Ore~\cite{O1955}. For a set $S$ of vertices in a graph, let $N(S)$
be the set of vertices adjacent to at least one vertex of $S$.

\begin{theorem}[Hall~\cite{H1935} and Ore~\cite{O1955}]\label{thm-2.3}
Let $\nu$ be the size of a maximum matching in a bipartite graph with
parts $V_1$ and $V_2$. Then
\[
 |V_1|-\nu=\max_{S\subseteq V_1}\bigl(|S|-|N(S)|\bigr).
\]
\end{theorem}

The remaining two results concern intersecting families. To avoid a
clash with the parameter $k$, we write $\ell$ for the uniformity. For
$x\in[n]$, the \emph{full star} of $x$ in $\binom{[n]}{\ell}$ is the
family of all $\ell$-subsets of $[n]$ containing $x$. The next theorem consists of
the Erd\H{o}s--Ko--Rado bound~\cite{EKR1961} and its equality case. For
$n>2\ell$, the equality case follows from the theorem of Hilton and
Milner~\cite{HM1967}. It states that every intersecting family in
$\binom{[n]}{\ell}$ that is not contained in a full star has at most
$\binom{n-1}{\ell-1}-\binom{n-\ell-1}{\ell-1}+1$ members. For $n>2\ell$
and $\ell\ge 2$, this number is smaller than $\binom{n-1}{\ell-1}$,
because $\binom{n-\ell-1}{\ell-1}\ge 2$.

\begin{theorem}[Erd\H{o}s, Ko and Rado~\cite{EKR1961}]\label{thm-2.4}
Let $\ell\ge 2$ and $n\ge 2\ell$, and let $\F\subseteq\binom{[n]}{\ell}$
be an intersecting family. Then $|\F|\le\binom{n-1}{\ell-1}$. If
$n>2\ell$, then equality holds if and only if $\F$ is a full star in
$\binom{[n]}{\ell}$.
\end{theorem}

Finally, we need Frankl's classification~\cite{F1990} of the largest
intersecting $k$-Sperner families; see also~\cite[Theorem~1.6]{BLP2023}.
We state the case $n=2r+2$, which is the case used in
Section~\ref{sec-5}.

\begin{theorem}[Frankl~\cite{F1990}]\label{thm-2.5}
Let $2\le k\le r$ and $n=2r+2$. A family $\F\subseteq 2^{[n]}$ is a
largest intersecting $k$-Sperner family if and only if there is a point
$x\in[n]$ such that $\F$ consists of the $(r+1)$-sets containing $x$, all
sets of sizes $r+2,\ldots,r+k$, and the $(r+k+1)$-sets avoiding $x$.
\end{theorem}

%======================================================================
\section{Paired compressions and a reduction principle}\label{sec-3}

This section separates the chain condition from the union condition.
Recall that $w_k(\D)$ denotes the largest size of a $k$-Sperner subfamily
of a family $\D$. We first show that paired compressions of a downset
never decrease $w_k$ (Lemma~\ref{lem-3.1}). We then deduce a reduction principle for
hereditary constraints (Theorem~\ref{thm-3.2}). Finally,
Lemma~\ref{lem-3.3} provides compressions that preserve the union
condition, and Corollary~\ref{cor-3.4} completes the reduction for
Frankl's problem.

\subsection{Paired compressions and the width of a downset}\label{sec-3.1}

A family $\D\subseteq 2^{[n]}$ is a \emph{downset} if it contains every
subset of each of its members. The \emph{downward closure} $\F^{\down}$ of a
family $\F$ is the smallest downset containing $\F$, that is, the family
of all subsets of members of $\F$. 
Fix $v\in[n]$ and an \emph{involution} $\pi$ of $[n]\setminus\{v\}$, that
is, a permutation of $[n]\setminus\{v\}$ with $\pi(\pi(x))=x$ for every
$x$. Equivalently, there are pairwise disjoint two-element sets
$\{a_1,b_1\},\ldots,\{a_p,b_p\}\subseteq[n]\setminus\{v\}$ with $p\ge 0$
such that $\pi$ exchanges $a_i$ and $b_i$ for every $i$ and fixes every
other point of $[n]\setminus \{v\}$. The identity map is the case $p=0$. 

We extend
$\pi$ to $[n]$ by setting $\pi(v)=v$. We write
$\pi X=\{\pi(x):x\in X\}$ for a set $X\subseteq[n]$, and
$\pi\A=\{\pi X:X\in\A\}$ for a family $\A$ of sets. For every
$X\subseteq[n]\setminus\{v\}$, we call the sets $X$ and $\pi X\cup\{v\}$
\emph{partners}. Since $\pi$ is an involution, the partner of a set
$Y\cup\{v\}$ with $v\notin Y$ is $\pi Y$. Hence, every subset of $[n]$ has
exactly one partner, and the pairs of partners partition $2^{[n]}$. Each
pair consists of one set avoiding $v$ and one set containing $v$. 

The
\emph{paired compression} $C=C_{v,\pi}$ maps a family
$\E\subseteq 2^{[n]}$ to the family $C\E$ obtained as follows. For every
$Y\subseteq[n]\setminus\{v\}$ with $Y\cup\{v\}\in\E$ and $\pi Y\notin\E$,
we replace $Y\cup\{v\}$ by $\pi Y$. All other members of $\E$ remain
unchanged. Distinct pairs are disjoint, so these replacements do not
interfere with each other. For $\pi=\mathrm{id}$, the map $C$ is the usual
down-compression at $v$, which replaces $Y\cup\{v\}$ by $Y$ whenever
$Y\notin\E$. In general, $C$ is the downward form of the paired
compressions used by Russell~\cite[Section~3.2]{R2012}.  
It is convenient to describe $C$ through the two sections
\[
 \E_0=\{X\in\E:v\notin X\}
 \quad\text{and}\quad
 \E_1=\{X\subseteq[n]\setminus\{v\}:X\cup\{v\}\in\E\}.
\]
Members of $\E$ that avoid $v$ are never replaced. A set $X$ avoiding
$v$ also enters $C\E$ when its partner $\pi X\cup\{v\}$ is replaced by
$X$. Hence, a set $X$ avoiding $v$ belongs to $C\E$ if and only if
$X\in\E$ or $\pi X\cup\{v\}\in\E$. A set $Y\cup\{v\}$ with $v\notin Y$
stays in $C\E$ if and only if both $Y\cup\{v\}$ and its partner $\pi Y$
belong to $\E$. Since $\pi$ is an involution, $\pi X\in\E_1$ is
equivalent to $X\in\pi\E_1$, and $\pi Y\in\E_0$ is equivalent to
$Y\in\pi\E_0$. In other words,
\begin{equation}\label{eq-3.1}
 (C\E)_0=\E_0\cup\pi\E_1
 \quad\text{and}\quad
 (C\E)_1=\E_1\cap\pi\E_0.
\end{equation}
We record three consequences of~\eqref{eq-3.1}.
\begin{enumerate}[label=\textup{(P\arabic*)},leftmargin=2.6em]
\item We have $|C\E|=|\E|$. Indeed, $\pi$ maps $\E_0\cap\pi\E_1$
      bijectively onto $\pi\E_0\cap\E_1$, so
      \[
       |C\E|=|\E_0\cup\pi\E_1|+|\E_1\cap\pi\E_0|
       =|\E_0|+|\E_1|-|\E_0\cap\pi\E_1|+|\E_1\cap\pi\E_0|
       =|\E_0|+|\E_1|=|\E|.
      \]
      In addition, $\E\subseteq\E'$ implies $C\E\subseteq C\E'$, because
      both sections in~\eqref{eq-3.1} grow when $\E_0$ and $\E_1$ grow.
\item If $\E$ is a downset, then so is $C\E$. Indeed, a family is a
      downset if and only if its two sections are downsets and its second
      section is contained in its first section. Thus, $\E_0$ and $\E_1$
      are downsets with $\E_1\subseteq\E_0$. Since $\pi$ maps downsets to
      downsets, \eqref{eq-3.1} shows that the sections of $C\E$ are
      downsets with $(C\E)_1\subseteq\E_1\subseteq\E_0\subseteq(C\E)_0$.
\item If $C\E\ne\E$, then $C$ replaces some members $Y\cup\{v\}$ by
      sets $\pi Y$ with one element fewer. Therefore, $C$ strictly
      decreases the total size $\sum_{A\in\E}|A|$ of the members.
\end{enumerate}

\begin{lemma}\label{lem-3.1}
Let $k\ge 1$. If $C$ is a paired compression and $\D$ is a downset, then
\[
 w_k(C\D)\ge w_k(\D).
\]
\end{lemma}

A paired compression need not map a $k$-Sperner family to a $k$-Sperner
family, so we cannot simply compress a largest $k$-Sperner subfamily of
$\D$. The key idea is to pass to the product poset $2^{[n]}\times[k]$.
There, $k$-Sperner families correspond to antichains, and every antichain
is the set of maximal elements of a downset. Compressions keep the size of
a downset and, as the essential observation~\eqref{eq-3.3} below shows, they
do not enlarge its shadow.

\begin{proof}
Equip $2^{[n]}\times[k]$ with the \emph{product order}, in which
$(X,i)\le (Y,j)$ if and only if $X\subseteq Y$ and $i\le j$.
A subset $\mathcal I$ of this poset is a \emph{downset} if
$q\in\mathcal I$ and $p\le q$ imply $p\in\mathcal I$.
An \emph{antichain} is a set of pairwise incomparable elements.
The \emph{width} of a family $\mathcal E\subseteq 2^{[n]}\times[k]$,
denoted by $\operatorname{width}(\mathcal E)$, is the maximum size
of an antichain contained in $\mathcal E$. The
proof has three steps. 

We first show that every family $\D\subseteq
2^{[n]}$ satisfies
\begin{equation}\label{eq-3.2}
 w_k(\D)=\width(\D\times[k]).
\end{equation}
Let $\F\subseteq\D$ be a $k$-Sperner family. For $A\in\F$, let $h(A)$
be the largest number of members of $\F$ in a chain of members of $\F$
whose largest member is $A$. Since $\F$ is $k$-Sperner, we have
$1\le h(A)\le k$. If
$A\subsetneq B$ are members of $\F$, then $h(B)>h(A)$. Hence, the pairs
$(A,k+1-h(A))$ with $A\in\F$ form an antichain of size $|\F|$ in
$\D\times[k]$. Indeed, distinct sets give distinct pairs, and if
$A\subsetneq B$, then the second coordinate of the pair of $A$ exceeds
that of $B$. Conversely, let $\mathcal{Q}$ be an antichain in
$\D\times[k]$. Two elements of $\mathcal{Q}$ with the same first
coordinate would be comparable, so the projection of $\mathcal{Q}$ onto
the first coordinate is injective. If $(A,i),(B,j)\in\mathcal{Q}$ and
$A\subsetneq B$, then $i>j$, since otherwise $(A,i)\le(B,j)$. Hence, the
second coordinates strictly decrease along every chain of projected
sets, and such a chain has at most $k$ members. Thus, the projection of
$\mathcal{Q}$ is a $k$-Sperner subfamily of $\D$ of size $|\mathcal{Q}|$,
which proves~\eqref{eq-3.2}.

Next, we show that paired compressions do not enlarge shadows. Let $C$ act
on $2^{[n]}\times[k]$ through the first coordinate, so that $(X,i)$ is paired
with $(\pi X\cup\{v\},i)$. The sections of a family
$\E\subseteq 2^{[n]}\times[k]$ are
\[
 \E_0=\{(X,i)\in\E:v\notin X\}
 \quad\text{and}\quad
 \E_1=\{(X,i):v\notin X,\ (X\cup\{v\},i)\in\E\},
\]
and $\pi$ acts on the first coordinate. With these definitions, the
same arguments show that~\eqref{eq-3.1} and (P1)--(P3) remain valid. An
element $(Y,j)$ is an
\emph{immediate predecessor} of $(X,i)$ if either $j=i$ and
$Y=X\setminus\{y\}$ for some $y\in X$, or $Y=X$ and $j=i-1$. The
\emph{shadow} $\partial\E$ is the set of all immediate predecessors of
members of $\E$. We claim that
\begin{equation}\label{eq-3.3}
 \partial(C\E)\subseteq C(\partial\E).
\end{equation}
We first express the sections of a shadow through the sections of the
family. Let $v\notin X$. The first coordinates of the immediate
predecessors of $(X,i)$ avoid $v$. The immediate predecessors of
$(X\cup\{v\},i)$ are $(X,i)$ and the elements $(Y\cup\{v\},j)$ for which
$(Y,j)$ is an immediate predecessor of $(X,i)$. Consequently, every family
$\E\subseteq 2^{[n]}\times[k]$ satisfies
\begin{equation}\label{eq-3.4}
 (\partial\E)_0=\partial\E_0\cup\E_1
 \quad\text{and}\quad
 (\partial\E)_1=\partial\E_1.
\end{equation}
We also use three simple properties of $\partial$. The map $\pi$
commutes with $\partial$, that is, $\partial(\pi\A)=\pi(\partial\A)$.
The shadow of a union is the union of the shadows, and
$\mathcal{X}\subseteq\mathcal{Y}$ implies
$\partial\mathcal{X}\subseteq\partial\mathcal{Y}$. Finally,
$\partial(\mathcal{X}\cap\mathcal{Y})\subseteq
\partial\mathcal{X}\cap\partial\mathcal{Y}$. We now
apply~\eqref{eq-3.4} to $C\E$, then~\eqref{eq-3.1} to $\E$, and
finally~\eqref{eq-3.1} and~\eqref{eq-3.4} to $\partial\E$. This gives
\begin{align*}
 (\partial(C\E))_0
 &=\partial\bigl((C\E)_0\bigr)\cup(C\E)_1
 =\partial\E_0\cup\pi\partial\E_1\cup(\E_1\cap\pi\E_0)\\
 &\subseteq\partial\E_0\cup\E_1\cup\pi\partial\E_1
 =(\partial\E)_0\cup\pi(\partial\E)_1=(C(\partial\E))_0
\end{align*}
and
\begin{align*}
 (\partial(C\E))_1
 &=\partial\bigl((C\E)_1\bigr)=\partial(\E_1\cap\pi\E_0)
 \subseteq\partial\E_1\cap\pi\partial\E_0\\
 &\subseteq\partial\E_1\cap\pi(\partial\E_0\cup\E_1)
 =(\partial\E)_1\cap\pi(\partial\E)_0=(C(\partial\E))_1.
\end{align*}
This proves~\eqref{eq-3.3}.

Finally, we compare the maximal elements of a downset with those of its
compression. Let $\mathcal{Q}$ be a largest
antichain in $\D\times[k]$, and let $\mathcal{I}$ be the downset of
$2^{[n]}\times[k]$ generated by $\mathcal{Q}$. Since $\D\times[k]$ is a
downset, we have $\mathcal{I}\subseteq\D\times[k]$. Moreover,
$\mathcal{Q}$ is the set
$\Max\mathcal{I}$ of maximal elements of $\mathcal{I}$. Let
$\mathcal{J}$ be a finite downset. An element of $\mathcal{J}$ is not
maximal if and only if it is an immediate predecessor of another element
of $\mathcal{J}$. Indeed, if $\alpha<\beta$ with $\beta\in\mathcal{J}$, then
$\alpha$ is an immediate predecessor of some $\gamma$ with
$\alpha<\gamma\le\beta$, and $\gamma\in\mathcal{J}$
because $\mathcal{J}$ is a downset. Since $\partial\mathcal{J}\subseteq
\mathcal{J}$, it follows that
$\lvert\Max\mathcal{J}\rvert=|\mathcal{J}|-|\partial\mathcal{J}|$.
By (P1) and (P2), the family $C\mathcal{I}$ is a downset with
$|C\mathcal{I}|=|\mathcal{I}|$. By (P1), we also have
$|C(\partial\mathcal{I})|=|\partial\mathcal{I}|$. Together
with~\eqref{eq-3.3}, this gives
\[
 \lvert\Max(C\mathcal{I})\rvert=|\mathcal{I}|-|\partial(C\mathcal{I})|
 \ge|\mathcal{I}|-|C(\partial\mathcal{I})|
 =|\mathcal{I}|-|\partial\mathcal{I}|=\lvert\Max\mathcal{I}\rvert.
\]
Since $C$ acts through the first coordinate, we have
$C(\D\times[k])=(C\D)\times[k]$. Hence, (P1) gives
$C\mathcal{I}\subseteq(C\D)\times[k]$, so $\Max(C\mathcal{I})$ is an
antichain in $(C\D)\times[k]$. Applying
\eqref{eq-3.2} to $C\D$ and to $\D$, we obtain
$w_k(C\D)\ge\lvert\Max(C\mathcal{I})\rvert\ge\lvert\Max\mathcal{I}\rvert=w_k(\D)$,
as required.
\end{proof}

\subsection{The reduction principle}\label{sec-3.2}

A family $\mathcal{P}$ of downsets of $2^{[n]}$ is \emph{hereditary} if
every downset contained in a member of $\mathcal{P}$ also belongs to
$\mathcal{P}$. For instance, the $s$-union downsets form a hereditary
family. The next theorem reduces a $k$-Sperner problem under a hereditary
constraint to a smaller class $\mathcal{T}$ of downsets.

\begin{theorem} \label{thm-3.2}
Let $\mathcal{P}$ be a nonempty hereditary family of downsets of
$2^{[n]}$, and let $\mathcal{T}\subseteq\mathcal{P}$. Suppose that every
$\D\in\mathcal{P}\setminus\mathcal{T}$ admits a paired compression $C$
with $C\D\ne\D$ and $C\D\in\mathcal{P}$. Then, for every family $\F$ with
$\F^{\down}\in\mathcal{P}$, there is $\D\in\mathcal{T}$ with
$|\D|=|\F^{\down}|$ and $w_k(\F^{\down})\le w_k(\D)$ for every $k\ge 1$. In
particular, for every $k\ge 1$,
\[
 \max\bigl\{|\F|:\F\text{ is $k$-Sperner and }\F^{\down}\in\mathcal{P}\bigr\}
 =\max\bigl\{w_k(\D):\D\in\mathcal{T}\bigr\}.
\]
\end{theorem}

\begin{proof}
We compress $\F^{\down}$ until we reach $\mathcal{T}$. Put $\D^{(0)}=\F^{\down}$.
As long as $\D^{(i)}\notin\mathcal{T}$, choose a paired compression $C$ with
$C\D^{(i)}\ne\D^{(i)}$ and $C\D^{(i)}\in\mathcal{P}$, and put $\D^{(i+1)}=C\D^{(i)}$. By
(P1)--(P3), every $\D^{(i+1)}$ is a downset with $|\D^{(i+1)}|=|\D^{(i)}|$ and
$\sum_{A\in\D^{(i+1)}}|A|<\sum_{A\in\D^{(i)}}|A|$. This total size is a
nonnegative integer, so the process stops after finitely many steps. It
stops only at a downset $\D\in\mathcal{T}$, and $|\D|=|\F^{\down}|$. The
sequence of compressions does not depend on $k$. Applying
Lemma~\ref{lem-3.1} at each step, we obtain $w_k(\F^{\down})\le w_k(\D)$
for every $k\ge 1$. If $\F$ is
$k$-Sperner, then $|\F|\le w_k(\F^{\down})\le w_k(\D)$. Conversely, every
$\D\in\mathcal{T}$ has a $k$-Sperner subfamily $\F$ of size $w_k(\D)$.
Since $\F^{\down}\subseteq\D$ and $\mathcal{P}$ is hereditary, we have
$\F^{\down}\in\mathcal{P}$, which proves the equality.
\end{proof}

\subsection{Compressing \texorpdfstring{$s$}{s}-union downsets}\label{sec-3.3}

We now construct suitable compressions for the union condition. For
$j\ge 0$, let $\K_j=L_0\cup\cdots\cup L_j$ be the Hamming ball of radius
$j$, and put $\K_{-1}=\varnothing$. Let $\D$ be a nonempty downset, and let
$m$ be the largest size of a member of $\D$. Then $\D\subseteq\K_m$. We
call $\D$ \emph{full} if $\K_{m-1}\subseteq\D$. By convention, the
empty downset is also full. Thus, a full downset is a Hamming ball plus part of
the next level.

\begin{lemma}\label{lem-3.3}
Let $\D$ be an $s$-union downset that is not full. Then there is a paired
compression $C$ with $C\D\ne\D$ such that $C\D$ is $s$-union.
\end{lemma}

The aim of our proof is to find a paired compression that replaces a
member $A$ of $\D$ by a missing set $B$ with one element fewer. Such a
compression may create two members whose union has $s+1$ elements, and
the delicate part of the proof is to rule this out. To get around this
difficulty, we choose $A$ and $B$ as close as possible. The essential
observation is that this choice makes $\D$ closed under all closer
replacements (see~\eqref{eq-3.5}), and this closure property controls every
new union.

\begin{proof}
Since the empty downset is full, $\D$ is nonempty. Let $m$ be the largest
size of a member of $\D$. Among all pairs $(A,B)$
with $A\in\D$, $B\notin\D$ and $|A|=|B|+1$, choose one that minimizes
$p=|B\setminus A|$. Such a pair exists. Indeed, since $\D$ is not full, it
misses some set $B$ with $|B|<m$, and $\D$ contains a set $A$ with $|A|=|B|+1$, because it is
a downset with a member of size $m$. Moreover, $p\ge 1$, since otherwise
$B\subseteq A$ and hence $B\in\D$. By the minimality of $p$, all sets $U$
and $W$ satisfy
\begin{equation}\label{eq-3.5}
 U\in\D,\quad |W|=|U|-1,\quad |W\setminus U|<p
 \quad\Longrightarrow\quad W\in\D.
\end{equation}

We first construct $C$. Since $|A|=|B|+1$ and $|B\setminus A|=p$, we
have $|A\setminus B|=p+1$, so we may choose $v\in A\setminus B$. Write
$(A\setminus B)\setminus\{v\}=\{a_1,\ldots,a_p\}$ and
$B\setminus A=\{b_1,\ldots,b_p\}$. Let $\pi$ exchange $a_i$ and $b_i$
for every $i\in[p]$ and fix every other point. Since
$v\notin\{a_1,b_1,\ldots,a_p,b_p\}$, the map $\pi$ is an involution of
$[n]\setminus\{v\}$. Let $C=C_{v,\pi}$.
Since
$\pi B\cup\{v\}=A\in\D$ and $B\notin\D$, the compression $C$ replaces $A$
by $B$, so $C\D\ne\D$.

In the sequel, our task is to show that $C\D$ is $s$-union.
By~\eqref{eq-3.1}, every member of $C\D$ outside $\D$ has the form
$\pi X$, where $v\notin X$ and $X\cup\{v\}\in\D$. We call such members
\emph{new}. Members of $C\D$ that are not new belong to $\D$, so every two
of them satisfy the union bound. Hence, it suffices to show that
$|\pi X\cup Z|\le s$ for every new member $\pi X$ and every member $Z$
of $C\D$. We distinguish three cases according to $Z$.

If $Z=\pi X'$ is also new, then both $X\cup\{v\}$ and $X'\cup\{v\}$
belong to $\D$. Since $\pi$ is a bijection and $v\notin X\cup X'$, we
obtain
\[
 |\pi X\cup\pi X'|=|X\cup X'|=|(X\cup\{v\})\cup(X'\cup\{v\})|-1\le s-1.
\]

If $Z=Y\cup\{v\}$ with $v\notin Y$, then $Y\in(C\D)_1\subseteq\pi\D_0$
by~\eqref{eq-3.1}, so $\pi Y\in\D$. The bijection $\pi$ fixes $v$ and
maps $\pi X\cup Y\cup\{v\}$ onto $X\cup\pi Y\cup\{v\}$. Since both
$X\cup\{v\}$ and $\pi Y$ belong to $\D$, it follows that
$|\pi X\cup Y\cup\{v\}|=|X\cup\pi Y\cup\{v\}|\le s$.

Finally, let $Z=Y$ be a member of $C\D$ that avoids $v$ and is not new,
so that $Y\in\D$. This is the only case that uses~\eqref{eq-3.5}.
Suppose, to the contrary, that $|\pi X\cup Y|>s$. Our first goal is to
show that, for every $i\in[p]$, the sets $X$ and $Y$ contain the same
element of $\{a_i,b_i\}$ and do not contain the other one. Fix
$i\in[p]$, and let $\pi_i$ exchange $a_j$ and $b_j$ for every $j\ne i$
and fix every other point. The set $\pi_iX$ has one element fewer than
$X\cup\{v\}$. Moreover, $\pi_i$ changes $X$ only inside the $p-1$ sets
$\{a_j,b_j\}$ with $j\ne i$, and it adds at most one new element in each
of them. Hence $|\pi_iX\setminus(X\cup\{v\})|\le p-1$, and
$\pi_iX\in\D$ by~\eqref{eq-3.5} applied with $U=X\cup\{v\}$ and
$W=\pi_iX$. Thus, 
$|\pi_iX\cup Y|\le s<|\pi X\cup Y|$. The set $\pi X$ arises from
$\pi_iX$ by exchanging $a_i$ and $b_i$. This exchange changes $\pi_iX$
only if $\pi_iX$ contains exactly one of $a_i$ and $b_i$, say $c$, and
then it replaces $c$ by the other element $c'$. The union with $Y$ then
grows only if $c\in Y$ and $c'\notin Y$. Thus, $\pi_iX$ and $Y$ contain
the same element $c$ of $\{a_i,b_i\}$, and neither of them contains $c'$.
Since $\pi_i$
fixes $a_i$ and $b_i$, the set $X$ meets $\{a_i,b_i\}$ exactly as
$\pi_iX$ does. As $i$ was arbitrary, the claim follows.

We now derive a contradiction. Choose $i\in[p]$, let $z$ be the element
of $\{a_i,b_i\}$ outside $X\cup Y$, and put $Y'=\pi Y\setminus\{z\}$.
Then $z\in\pi Y$, so $|Y'|=|Y|-1$. By the claim, $Y$ contains exactly one
element of each set $\{a_j,b_j\}$, and $\pi$ fixes every point outside
these sets. Hence $\pi Y\setminus Y$ consists of the $p$ elements of
$\{a_1,b_1,\ldots,a_p,b_p\}$ outside $Y$, and $z$ is one of them.
Therefore, $|Y'\setminus Y|=p-1$. By~\eqref{eq-3.5} applied with $U=Y$
and $W=Y'$, we obtain $Y'\in\D$. Since $z\in\pi Y\setminus X$, removing
$z$ from $\pi Y$ removes exactly one element from $X\cup\pi Y$. Since
$v\notin X\cup\pi Y$, adding $v$ adds exactly one element. Hence
$|(X\cup\{v\})\cup Y'|=|X\cup\pi Y|$. Moreover, $\pi$ maps $X\cup\pi Y$
onto $\pi X\cup Y$. As both $X\cup\{v\}$ and $Y'$ belong to $\D$, we
obtain
\[
 s\ge|(X\cup\{v\})\cup Y'|=|X\cup\pi Y|=|\pi X\cup Y|>s,
\]
a contradiction. Therefore, $C\D$ is $s$-union.
\end{proof}

\begin{corollary}\label{cor-3.4}
For every $s$-union family $\F\subseteq 2^{[n]}$, there is a full
$s$-union downset $\D$ with $|\D|=|\F^{\down}|$ and
$w_k(\F^{\down})\le w_k(\D)$ for every $k\ge 1$.
\end{corollary}

\begin{proof}
Passing to subsets does not enlarge unions, so $\F^{\down}$ is $s$-union.
Let $\mathcal{P}$ be the hereditary family of all $s$-union downsets, and
let $\mathcal{T}\subseteq\mathcal{P}$ consist of the full ones. By
Lemma~\ref{lem-3.3}, these families satisfy the hypothesis of
Theorem~\ref{thm-3.2}, which gives the corollary.
\end{proof}

%======================================================================
\section{A matching formula for the top level}\label{sec-4}

This section evaluates $w_k$ on full downsets and then proves
Theorems~\ref{thm-1.7} and~\ref{thm-1.8}. Throughout this section, let
$1\le k\le r$ and $b=r-k+1$. Recall that $\K_r=L_0\cup\cdots\cup L_r$,
that $w_k(\D)$ is the largest size of a $k$-Sperner subfamily of $\D$,
and that the $b$-shadow $\Delta_b\G$ of a family $\G\subseteq L_{r+1}$ is
the family of $b$-sets contained in members of $\G$. Recall also from
Section~\ref{sec-3.3} that a nonempty downset is \emph{full} if it
contains every set with fewer elements than its largest member.

\subsection{The matching formula}\label{sec-4.1}

Let $\HH\subseteq L_{r+1}$. We evaluate $w_k(\K_r\cup\HH)$ in two steps.
Lemma~\ref{lem-4.1} shows that every largest $k$-Sperner subfamily of
$\K_r\cup\HH$ lies in the top $k+1$ levels $b,\ldots,r+1$. Proposition~\ref{prop-4.2} then counts
such families by a matching argument. Neither step requires $\HH$ to be
intersecting.

\begin{lemma}\label{lem-4.1}
Let $1\le k\le r<n/2$ and $\HH\subseteq L_{r+1}$. Then every largest
$k$-Sperner subfamily of $\K_r\cup\HH$ lies in the levels
$b,\ldots,r+1$.
\end{lemma}

The idea of the proof is to push small members upward. We split a
largest $k$-Sperner family into $k$ antichains according to the height of
its members, and we replace the small members of each antichain by all
sets containing them on a suitable level. By Lubell's argument, each
such replacement strictly increases the size of the family.

\begin{proof}
Let $\F$ be a largest $k$-Sperner subfamily of $\K_r\cup\HH$. As in the
proof of Lemma~\ref{lem-3.1}, for $A\in\F$ let $h(A)$ be the largest
number of members of $\F$ in a chain of members of $\F$ whose largest
member is $A$. Then $1\le h(A)\le k$, and $h(B)>h(A)$ whenever
$A\subsetneq B$ are members of $\F$. Hence, for $1\le i\le k$, the
family $\A_i=\{A\in\F:h(A)=i\}$ is an antichain, and these antichains
partition $\F$. 
Put $d_i=b+i-1$. Since $d_i\ge b$, it suffices to show that every member
of $\A_i$ has at least $d_i$ elements.

To this end, let $\A_i^-=\{A\in\A_i:|A|<d_i\}$ be the family of small
members of $\A_i$. Recall that $\nabla_{d}\A$ is the family of all
$d$-sets containing a member of $\A$. We replace $\A_i$ by
\[
 \A_i'=(\A_i\setminus\A_i^-)\cup\nabla_{d_i}\A_i^-.
\]
Since $d_i\le d_k=r$, every $\A_i'$ is contained in $\K_r\cup\HH$. We check
three properties of these families.

First, each $\A_i'$ is an antichain, and the union defining it is
disjoint. Indeed, the members of $\nabla_{d_i}\A_i^-$ have the same size $d_i$,
and the members of $\A_i\setminus\A_i^-$ have at least $d_i$ elements.
Hence, the only possible containment between the two parts is
$S\subseteq R$ with $S\in\nabla_{d_i}\A_i^-$ and
$R\in\A_i\setminus\A_i^-$. In that case, $R$ would properly contain a
member of $\A_i^-$, which is impossible in the antichain $\A_i$.

Second, $|\A_i'|>|\A_i|$ whenever $\A_i^-\ne\varnothing$. To see this,
we choose a maximal chain of
$2^{[n]}$ uniformly at random. It meets at most one member of the
antichain $\A_i^-$, and it meets a given set $A$ with probability
$1/\binom{n}{|A|}$. Hence, it meets $\A_i^-$ with probability
$\sum_{A\in\A_i^-}1/\binom{n}{|A|}$. If it meets a member of $\A_i^-$,
then its member with $d_i$ elements contains this member, and therefore
belongs to $\nabla_{d_i}\A_i^-$. The member of the chain with $d_i$
elements is uniformly distributed on $L_{d_i}$, so it lies in
$\nabla_{d_i}\A_i^-$ with probability
$|\nabla_{d_i}\A_i^-|/\binom{n}{d_i}$. Consequently,
\[
 \frac{|\nabla_{d_i}\A_i^-|}{\binom{n}{d_i}}
 \ \ge\ \sum_{A\in\A_i^-}\frac{1}{\binom{n}{|A|}}
 \ >\ \frac{|\A_i^-|}{\binom{n}{d_i}}.
\]
The last inequality holds because $|A|<d_i\le r<n/2$ for every
$A\in\A_i^-$. Consequently,
$|\A_i'|=|\A_i|-|\A_i^-|+|\nabla_{d_i}\A_i^-|$ is larger than $|\A_i|$.

Third, the families $\A_1',\ldots,\A_k'$ are pairwise disjoint. The
families $\A_i\setminus\A_i^-$ are pairwise disjoint. For $i\ne j$, the
families $\nabla_{d_i}\A_i^-$ and $\nabla_{d_j}\A_j^-$ are disjoint,
because their members have the distinct sizes $d_i$ and $d_j$. It
remains to show that no $S\in\nabla_{d_i}\A_i^-$ coincides with a member
$R\in\A_j\setminus\A_j^-$ for some $j\ne i$. Suppose that $S=R$. Then
$R$ properly contains a member $A$ of $\A_i^-$. Since $h(A)=i$ and
$h(R)=j$, this gives $j>i$. However, $|R|=d_i<d_j$, so
$R\in\A_j^-$, a contradiction.

Combining these three facts, we see that $\A_1'\cup\cdots\cup\A_k'$ is a
$k$-Sperner subfamily of $\K_r\cup\HH$. Indeed, a chain of $k+1$ members
would contain two members of the same antichain $\A_i'$. By the first
and third facts, this family has size
$\sum_{i=1}^{k}|\A_i'|$. If some $\A_i^-$ were nonempty, the second fact
would give $\sum_{i=1}^{k}|\A_i'|>\sum_{i=1}^{k}|\A_i|=|\F|$, which
contradicts the maximality of $\F$. Therefore, every $\A_i^-$ is empty, every
member of $\F$ has at least $b$ elements, and $\F$ lies in the levels
$b,\ldots,r+1$.
\end{proof}

\begin{proposition}\label{prop-4.2}
Let $1\le k\le r<n/2$ and $\HH\subseteq L_{r+1}$. Then
\[
 w_k(\K_r\cup\HH)=\sum_{j=b}^{r}\binom{n}{j}
 +\max_{\G\subseteq\HH}\bigl(|\G|-|\Delta_b\G|\bigr).
\]
In particular, $L_b\cup\cdots\cup L_r$ is the unique largest $k$-Sperner
subfamily of $\K_r$.
\end{proposition}

\begin{proof}
Let $\F$ be a largest $k$-Sperner subfamily of $\K_r\cup\HH$. By
Lemma~\ref{lem-4.1}, we have $\F\subseteq L_b\cup\cdots\cup L_r\cup\HH$.
Consider the bipartite graph between $\HH$ and $L_b$ in which $H\in\HH$
and $B\in L_b$ are adjacent if $B\subseteq H$, and let $\nu$ be the size of
a maximum matching. Let $\mathcal{B}\subseteq L_b$ and
$\mathcal{U}\subseteq\HH$ be the sets covered by a maximum matching, and
let $f\colon\mathcal{B}\to\mathcal{U}$ map each matched $b$-set to the
member of $\HH$ matched with it. The theorem of Lehman and Ron (Theorem~\ref{thm-2.2}) with
$a=b$ and $c=r+1$ gives $\nu$ pairwise disjoint saturated chains, each
starting in $\mathcal{B}$ and ending in $\mathcal{U}$. Each of these
chains meets every level from $b$ to $r+1$, so it has $k+1$ members, and
it lies in $L_b\cup\cdots\cup L_r\cup\HH$. Since $\F$ is $k$-Sperner, it
misses at least one member of each chain. The chains are pairwise
disjoint, so $\F$ misses at least $\nu$ members of
$L_b\cup\cdots\cup L_r\cup\HH$. Therefore,
\[
 |\F|\le\sum_{j=b}^{r}\binom{n}{j}+|\HH|-\nu.
\]
The neighborhood of $\G\subseteq\HH$ in this graph is $\Delta_b\G$. Hence, 
the deficiency form of Hall's theorem (Theorem~\ref{thm-2.3}), applied
with $V_1=\HH$ and $V_2=L_b$, gives
$|\HH|-\nu=\max_{\G\subseteq\HH}(|\G|-|\Delta_b\G|)$. Conversely, let
$\G\subseteq\HH$ attain this maximum. As shown after
Example~\ref{exam-1.5}, the family~\eqref{eq-1.1} is $k$-Sperner for every
$\G\subseteq L_{r+1}$, intersecting or not. It is contained in
$\K_r\cup\HH$, and its size equals the upper bound above. This proves the formula for
$w_k(\K_r\cup\HH)$ stated in the proposition.

Finally, let $\HH=\varnothing$. Then the maximum in the formula is $0$,
attained by $\G=\varnothing$. By Lemma~\ref{lem-4.1}, every largest
$k$-Sperner subfamily of $\K_r$ lies in the levels $b,\ldots,r$. The
formula shows that it has size $\sum_{j=b}^{r}\binom{n}{j}$, so it
consists of all these levels.
\end{proof}

%\begin{remark}\label{rem-4.3}The upper bound in the proof of Proposition~\ref{prop-4.2} is an instance of the easy direction of the Greene--Kleitman theorem~\cite{GK1976}. This theorem states that $w_k(\D)$ is the minimum of $\sum_{\mathcal{C}}\min\{|\mathcal{C}|,k\}$ over all partitions of $\D$ into chains $\mathcal{C}$. The easy direction holds because a $k$-Sperner subfamily of $\D$ meets each chain $\mathcal{C}$ in at most $\min\{|\mathcal{C}|,k\}$ sets. Put $\D'=L_b\cup\cdots\cup L_r\cup\HH$, and partition $\D'$ into the $\nu$ chains from the proof and one-element chains. This partition gives \[  \sum_{\mathcal{C}}\min\{|\mathcal{C}|,k\}=k\nu+\bigl(|\D'|-(k+1)\nu\bigr)=|\D'|-\nu.\] By Lemma~\ref{lem-4.1} and Proposition~\ref{prop-4.2}, we have $w_k(\D')=w_k(\K_r\cup\HH)=|\D'|-\nu$. Hence, the chains of Lehman and Ron yield an optimal partition in the Greene--Kleitman theorem for $\D'$. \end{remark}

\subsection{\texorpdfstring{Proof of Theorem~\ref{thm-1.7}}{Proof of Theorem 1.7}}\label{sec-4.2}

The upper bound follows from Corollary~\ref{cor-3.4} and
Proposition~\ref{prop-4.2}. The equality case needs more care when
$n=2r+1$, because the Katona $s$-union theorem has many extremal families. In this boundary case, the trick of the proof is to pair each
member of the family with its complement.

\begin{proof}[\textbf{Proof of Theorem~\ref{thm-1.7}}]
Let $\F\subseteq 2^{[n]}$ be a $2r$-union $k$-Sperner family, and recall
that $\F^{\down}$ is the family of all subsets of members of $\F$. By
Corollary~\ref{cor-3.4}, there is a full $2r$-union downset $\D^*$ with
$|\D^*|=|\F^{\down}|$ and $w_k(\F^{\down})\le w_k(\D^*)$. Since $\F$ is a
$k$-Sperner subfamily of $\F^{\down}$, we obtain
\[
 |\F|\le w_k(\F^{\down})\le w_k(\D^*).
\]
We first show that $\D^*\subseteq\K_r$. Otherwise, the largest member of
$\D^*$ has $m\ge r+1$ elements. As a downset, $\D^*$ then contains an
$(r+1)$-set $A$. As a full downset, it contains every set with fewer than
$m$ elements, and in particular every $r$-set. Since
$n-(r+1)\ge r$, some $r$-set is disjoint from $A$, and its union with $A$
has $2r+1$ elements, a contradiction. Hence $\D^*\subseteq\K_r$. Since
$n>2r$, Proposition~\ref{prop-4.2} with $\HH=\varnothing$ gives
\[
 |\F|\le w_k(\D^*)\le w_k(\K_r)=\sum_{j=b}^{r}\binom{n}{j}.
\]
The family $L_b\cup\cdots\cup L_r$ attains this bound. It is $2r$-union
because its members have at most $r$ elements, and it is $k$-Sperner
because it consists of $k$ levels.

It remains to determine the equality case. Suppose that
$|\F|=\sum_{j=b}^{r}\binom{n}{j}$.

\textbf{Case 1: $n\ge 2r+2$.} The inequalities above give
$w_k(\D^*)=w_k(\K_r)$. Hence, a largest $k$-Sperner subfamily of $\D^*$ is
also a largest $k$-Sperner subfamily of $\K_r$, and it equals
$L_b\cup\cdots\cup L_r$ by Proposition~\ref{prop-4.2}. In particular,
$L_r\subseteq\D^*$. Since $\D^*$ is a downset contained in $\K_r$, we
obtain $\D^*=\K_r$, and therefore $|\F^{\down}|=|\D^*|=|\K_r|$. Since
$\F^{\down}$ is $2r$-union and $2r\le n-2$, the equality case of the Katona
$s$-union theorem (Theorem~\ref{thm-1.2}(i)) gives $\F^{\down}=\K_r$. Thus,
$\F$ is a $k$-Sperner subfamily of $\K_r$ with
$|\F|=\sum_{j=b}^{r}\binom{n}{j}=w_k(\K_r)$, that is, a largest one.
Proposition~\ref{prop-4.2} now yields $\F=L_b\cup\cdots\cup L_r$. This
settles Case~1.

\textbf{Case 2: $n=2r+1$.} Let $\F^c=\{A^c:A\in\F\}$. If both $A$ and
$A^c$ belonged to $\F$, then their union $[n]$ would have $2r+1>2r$
elements.
Hence, $\F\cap\F^c=\varnothing$. Complementation reverses chains, so $\F^c$
is $k$-Sperner. A chain in $\F\cup\F^c$ consists of a chain in $\F$ and a
chain in $\F^c$, so it has at most $2k$ members. Thus, $\F\cup\F^c$ is
$2k$-Sperner. Moreover, as $j$ runs through $b,\ldots,r$, the number
$n-j$ runs through $r+k,\ldots,r+1$. Since
$\binom{n}{j}=\binom{n}{n-j}$, we obtain
\[
 |\F\cup\F^c|=2|\F|=\sum_{j=b}^{r}\binom{n}{j}+\sum_{j=r+1}^{r+k}\binom{n}{j}
 =\sum_{j=b}^{r+k}\binom{n}{j}.
\]
Our first goal is to show that
\begin{equation}\label{eq-4.1}
 \F\cup\F^c=L_b\cup\cdots\cup L_{r+k}.
\end{equation}
For $0\le j\le n$, let $x_j=|(\F\cup\F^c)\cap L_j|/\binom{n}{j}$ be the
proportion of the level $L_j$ covered by $\F\cup\F^c$, and let
$\delta=\sum_{j=b}^{r+k}(1-x_j)\ge 0$. The LYM inequality
(Theorem~\ref{thm-2.1}), applied to the $2k$-Sperner family
$\F\cup\F^c$, gives $\sum_{j=0}^{n}x_j\le 2k$. The range $b,\ldots,r+k$
contains exactly $2k$ indices, so the values $x_j$ with $j<b$ or $j>r+k$
sum to at most $2k-\sum_{j=b}^{r+k}x_j=\delta$. On the other hand,
comparing the size of $\F\cup\F^c$ with $\sum_{j=b}^{r+k}\binom{n}{j}$
gives
\[
 \sum_{j=b}^{r+k}(1-x_j)\binom{n}{j}
 =\sum_{j<b\text{ or }j>r+k}x_j\binom{n}{j}.
\]
Since $r+k=n-b$, each of the levels $b,\ldots,r+k$ has at least
$\binom{n}{b}$ members, and every other level has at most
$\binom{n}{b-1}$ members. Hence, the left-hand side is at least
$\delta\binom{n}{b}$, while the right-hand side is at most
$\delta\binom{n}{b-1}$. This gives
$\delta\bigl(\binom{n}{b}-\binom{n}{b-1}\bigr)\le 0$. Since
$b-1<b\le r<n/2$, we have $\binom{n}{b}>\binom{n}{b-1}$, so $\delta=0$.
Thus, $x_j=1$ for $b\le j\le r+k$. Both sides of the last identity then
vanish, so $x_j=0$ for all other $j$. This proves~\eqref{eq-4.1}.

It now suffices to show that $\F\subseteq\K_r$, since
Proposition~\ref{prop-4.2} then yields $\F=L_b\cup\cdots\cup L_r$.
We first observe that, if $X\in\F\cup\F^c$ and $Y\in\F$ satisfy
$X\subseteq Y$, then $X\in\F$. Indeed, otherwise $X^c\in\F$, and
$X^c\cup Y\supseteq X^c\cup X=[n]$ has $2r+1>2r$ elements.
Suppose that $\F$ has a member $Z$ with at least $r+1$ elements. Choose a
chain $Z_b\subsetneq Z_{b+1}\subsetneq\cdots\subsetneq Z_{r+1}\subseteq Z$
with $|Z_j|=j$ for every $j$. Each $Z_j$ lies in $\F\cup\F^c$
by~\eqref{eq-4.1}, so $Z_j\in\F$ by the previous observation. We obtain a
chain of $k+1$ members of $\F$, contrary to the chain condition. This
settles Case~2 and completes the proof.
\end{proof}

\subsection{\texorpdfstring{Proof of Theorem~\ref{thm-1.8}}{Proof of Theorem 1.8}}\label{sec-4.3}

\begin{proof}[\textbf{Proof of Theorem~\ref{thm-1.8}}]
Let $\F\subseteq 2^{[n]}$ be a $(2r+1)$-union $k$-Sperner family. As in
the proof of Theorem~\ref{thm-1.7}, Corollary~\ref{cor-3.4} gives a full
$(2r+1)$-union downset $\D^*$ with
$|\F|\le w_k(\F^{\down})\le w_k(\D^*)$. If $\D^*$ contained a set with at
least $r+2$ elements, then, being full, it would contain $L_{r+1}$. Since
$n\ge 2r+2$, this level has two disjoint members, whose union has $2r+2$
elements, a contradiction. Thus, $\D^*\subseteq\K_r\cup\HH$, where
$\HH=\D^*\cap L_{r+1}$. Two members of $\HH$ have a union of size at most
$2r+1$, so they intersect. Consequently, every subfamily of $\HH$ is
intersecting, and its value $|\G|-|\Delta_b\G|$ is at most $g(n,r,k)$ by
the definition~\eqref{eq-1.2}. Since $\D^*\subseteq\K_r\cup\HH$ and
$n\ge 2r+2>2r$, Proposition~\ref{prop-4.2} gives
\begin{align*}
 |\F|\le w_k(\D^*)\le w_k(\K_r\cup\HH)
 =\sum_{j=b}^{r}\binom{n}{j}
   +\max_{\G\subseteq\HH}\bigl(|\G|-|\Delta_b\G|\bigr) 
 \le\sum_{j=b}^{r}\binom{n}{j}+g(n,r,k).
\end{align*}
Conversely, let $\G$ attain the maximum in~\eqref{eq-1.2}. By
Example~\ref{exam-1.5}, the family~\eqref{eq-1.1} is $(2r+1)$-union and
$k$-Sperner, and its size equals this bound.
\end{proof}

%======================================================================
\section{The deep intersecting shadow problem}\label{sec-5}

Theorem~\ref{thm-1.8} reduces the odd case to the evaluation of
$g(n,r,k)$. Recall from~\eqref{eq-1.2} that $g(n,r,k)$ is the largest
value of $|\G|-|\Delta_b\G|$ over all intersecting families
$\G\subseteq L_{r+1}$, where $b=r-k+1$. This section proves
Theorem~\ref{thm-1.10}, which covers the smallest admissible $n$ and the
largest admissible $k$.

\subsection{\texorpdfstring{Proof of Theorem~\ref{thm-1.10}(i)}{Proof of Theorem 1.10(i)}}\label{sec-5.1}

For $n=2r+2$, complementation turns intersecting families into
$(2r+1)$-union families. Hence, Theorem~\ref{thm-1.10}(i) follows from
Frankl's classification of the largest intersecting $k$-Sperner families
(Theorem~\ref{thm-2.5}).

\begin{proof}[\textbf{Proof of Theorem~\ref{thm-1.10}(i)}]
Let $n=2r+2$, and for $x\in[n]$ put
$\G_x=\binom{[n]\setminus\{x\}}{r+1}$. By Frankl's classification
(Theorem~\ref{thm-2.5}), every largest intersecting $k$-Sperner family in
$2^{[n]}$ consists of the $(r+1)$-sets containing some point $x$, all
sets of sizes $r+2,\ldots,r+k$, and the $(r+k+1)$-sets avoiding $x$. We
take complements level by level, using $n=2r+2$. The complements of the
$(r+1)$-sets containing $x$ are the $(r+1)$-sets avoiding $x$, which form
$\G_x$. The complements of the sets of sizes $r+2,\ldots,r+k$ are the
sets of sizes $r,\ldots,b+1$. The complements of the $(r+k+1)$-sets
avoiding $x$ are the $b$-sets containing $x$. Since
$|[n]\setminus\{x\}|=2r+1\ge r+1$, every $b$-set avoiding $x$ lies in a
member of $\G_x$, so $\Delta_b\G_x$ consists of all $b$-sets avoiding
$x$. Hence, the $b$-sets containing $x$ form $L_b\setminus\Delta_b\G_x$,
and the complements of the members of such a family form exactly the
family~\eqref{eq-1.1} with $\G=\G_x$. Complementation is a
size-preserving bijection between the intersecting $k$-Sperner families
and the $(2r+1)$-union $k$-Sperner families in $2^{[n]}$. Hence, the
maximum in Theorem~\ref{thm-1.8} equals the size of the
family~\eqref{eq-1.1} with $\G=\G_x$. By
Example \ref{exam-1.5}, this size is
$\sum_{j=b}^{r}\binom{n}{j}+|\G_x|-|\Delta_b\G_x|$. Comparing it with
Theorem~\ref{thm-1.8}, we obtain
\[
 g(2r+2,r,k)=|\G_x|-|\Delta_b\G_x|
 =\binom{2r+1}{r+1}-\binom{2r+1}{b}.
\]
Conversely, let $\G$ attain the maximum in~\eqref{eq-1.2}. By
Theorem~\ref{thm-1.8}, the family~\eqref{eq-1.1} is a largest
$(2r+1)$-union $k$-Sperner family, so the family of its complements is a
largest intersecting $k$-Sperner family. The other members
of~\eqref{eq-1.1} have at most $r$ elements, so their complements have at
least $r+2$ elements. Hence, the $(r+1)$-sets in the latter family are
exactly the complements of the members of $\G$. By
Theorem~\ref{thm-2.5}, they are the $(r+1)$-sets containing some point
$x$. Taking complements again, we obtain $\G=\G_x$, that is, $\G$
consists of all $(r+1)$-subsets of the $(2r+1)$-set $[n]\setminus\{x\}$.
\end{proof}

\subsection{\texorpdfstring{Proof of Theorem~\ref{thm-1.10}(ii)}{Proof of Theorem 1.10(ii)}}\label{sec-5.2}

For $k=r$, we have $b=1$. The $1$-shadow of a family $\G$ consists of the
singletons $\{x\}$ with $x\in\bigcup\G$, so~\eqref{eq-1.2} compares the
size of an intersecting family with the size of its ground set. The
Erd\H{o}s--Ko--Rado theorem and its uniqueness part
(Theorem~\ref{thm-2.4}) decide this comparison. We split the families according
to whether their ground set is large enough for the Erd\H{o}s--Ko--Rado
theorem to apply.

\begin{proof}[\textbf{Proof of Theorem~\ref{thm-1.10}(ii)}]
Let $k=r$, so that $b=1$, and let $n\ge 2r+3$. Let
$\G\subseteq L_{r+1}$ be a nonempty intersecting family with ground set
$S=\bigcup\G$ of size $m$. Then $|\G|-|\Delta_1\G|=|\G|-m$. For
$x\in[n]$, the full star $\{A\in L_{r+1}:x\in A\}$ has ground set $[n]$ and
size $\binom{n-1}{r}$, so it gives the value $\binom{n-1}{r}-n$. This
value is positive. Indeed, $2\le r\le(n-1)/2$ gives
$\binom{n-1}{r}\ge\binom{n-1}{2}=(n-1)(n-2)/2>n$, since $n\ge 7$. Hence, 
the empty family, which gives the value $0$, is not optimal. It remains to show that every nonempty intersecting
family other than a full star gives a smaller value. Put
\[
 \varphi(m)=\binom{m-1}{r}-m
 \quad\text{and}\quad
 \psi(m)=\binom{m}{r+1}-m.
\]
For a ground set $S$ of size $m$, the full star of a point in
$\binom{S}{r+1}$ gives the value $\varphi(m)$, and the complete family
$\binom{S}{r+1}$ gives the value $\psi(m)$.

Suppose first that $m\ge 2r+2$. Then the Erd\H{o}s--Ko--Rado theorem
(Theorem~\ref{thm-2.4}) with $\ell=r+1$, applied to $\G$ as a family of
subsets of $S$, gives $|\G|\le\binom{m-1}{r}$. The function $\varphi$ is
strictly increasing for $m\ge 2r+2$. Indeed, Pascal's rule gives
$\varphi(m+1)-\varphi(m)=\binom{m-1}{r-1}-1$, and
$\binom{m-1}{r-1}\ge 2$ because $1\le r-1<m-1$. Since $m\le n$, we
obtain $|\G|-m\le\varphi(m)\le\varphi(n)$. Equality forces $m=n$ and
$|\G|=\binom{n-1}{r}$. Since $n>2(r+1)$, the equality case of
Theorem~\ref{thm-2.4} shows that $\G$ is a full star in $L_{r+1}$.

Now suppose that $m\le 2r+1$. Since the members of $\G$ have $r+1$
elements, we have $m\ge r+1$ and $|\G|\le\binom{m}{r+1}$, so
$|\G|-m\le\psi(m)$. The function $\psi$ is nondecreasing for
$m\ge r+1$, because $\psi(m+1)-\psi(m)=\binom{m}{r}-1\ge 0$. Hence
$|\G|-m\le\psi(m)\le\psi(2r+1)$. On the other hand,
$\varphi(n)\ge\varphi(2r+3)$, because $\varphi$ is increasing for
$m\ge 2r+2$. Pascal's rule gives
$\binom{2r+2}{r}=\binom{2r+1}{r}+\binom{2r+1}{r-1}$ and
$\binom{2r+1}{r}=\binom{2r+1}{r+1}$, so
\[
 \varphi(2r+3)=\binom{2r+2}{r}-(2r+3)
 =\psi(2r+1)+\binom{2r+1}{r-1}-2
 >\psi(2r+1),
\]
since $\binom{2r+1}{r-1}\ge\binom{2r+1}{1}\ge 5$ for $r\ge 2$. Thus, every family with
$m\le 2r+1$ gives a value smaller than $\varphi(n)$. This proves that
$g(n,r,r)=\binom{n-1}{r}-n$ and that the full stars are the only
maximizers.
\end{proof}

For $n=2r+2$ and $k=r$, a full star gives the value
$\varphi(2r+2)=\psi(2r+1)-1$. This is one less than the value
$\psi(2r+1)$ of the family of all $(r+1)$-subsets of a $(2r+1)$-set. This
explains why the maximizer changes between $n=2r+2$ and $n=2r+3$.

\section{A short proof of Kleitman's conjecture}
\label{sec-kleitman}

Recall that a $k$-chain is a chain with $k$ members.
For $k\ge 2$, let $c_k(\F)$ be the number of  $k$-chains
$A_1\subsetneq\cdots\subsetneq A_k$ in $\F$. The Erd\H{o}s
$(k-1)$-Sperner theorem determines the largest size of a family
$\F\subseteq 2^{[n]}$ with $c_k(\F)=0$. The corresponding
supersaturation problem is to minimize $c_k(\F)$ subject to
$|\F|=m$. 
List the levels $L_i$ in nondecreasing order of $|i-n/2|$,
placing $L_i$ before $L_{n-i}$ for $i<n/2$. Order the sets
within each level arbitrarily, and let $\G_m$ consist of the
first $m$ sets in the resulting order.
The following theorem confirms a long-standing conjecture of
Kleitman~\cite{K1968}.

\begin{theorem}[Samotij~\cite{S2019}]\label{thm-kleitman}
Let $k\ge 2$. If $\F\subseteq 2^{[n]}$ and $|\F|=m$, then
\[
 c_k(\F)\ge c_k(\G_m).
\]
\end{theorem}

We give a short proof using the paired compressions introduced
in Section~\ref{sec-3.1}.

\begin{proof}
Put $f(t)=c_k(\G_t)$. We first show that $f$ is convex.
Let $L_{r_1},\ldots,L_{r_{n+1}}$ be the levels in the order
specified above and put $a_j=\min\{r_j,n-r_j\}$.
Suppose that the $t$th set $A$ belongs to $L_{r_j}$.
Then $f(t)-f(t-1)$ counts the $k$-chains in $\G_t$ containing
$A$. The first $j$ levels are consecutive, and $L_{r_j}$
is the lowest or the highest of them. Taking complements
if $r_j>n/2$, we may assume that $|A|=a_j$ and that the
preceding $j-1$ levels are $L_{a_j+1},\ldots,L_{a_j+j-1}$.
Thus, $A$ is the smallest member of each such chain.
Replacing every other member $Y$ by $Y\setminus A$, we see
that $f(t)-f(t-1)$ is the number of $(k-1)$-chains in
\[
 \{X\subseteq[n-a_j]:1\le |X|\le j-1\}.
\]
Thus, $f(t)-f(t-1)$ depends only on $j$.
Since $a_{j+1}\le a_j$, we have
\[
 \{X\subseteq[n-a_j]:1\le |X|\le j-1\}
 \subseteq
 \{X\subseteq[n-a_{j+1}]:1\le |X|\le j\}.
\]
Hence, the number of such $(k-1)$-chains is nondecreasing
in $j$. It follows that $f(t)-f(t-1)$ is nondecreasing
in $t$, proving the convexity of $f$.

We may assume that $m\ge 1$. Let $\lambda=f(m)-f(m-1)$ and
define
\[
 P(\F)=c_k(\F)-\lambda|\F|.
\]
By the convexity of $f$ and the choice of $\lambda$, we have
\[
 P(\G_t)-P(\G_{t-1})
 =f(t)-f(t-1)-\lambda
 \begin{cases}
 \le 0, & 1\le t\le m,\\
 \ge 0, & m<t\le 2^n.
 \end{cases}
\]
Thus, $P(\G_t)\ge P(\G_m)$ for every $0\le t\le 2^n$.
It therefore suffices to show that $P$ attains its minimum
over all families in $2^{[n]}$ at some $\G_t$.

We first show that some union of levels minimizes $P$.
For distinct $i,j\in[n]$, let $\tau=(i\,j)$  be the transposition of $i$ and
$j$, and put
\[
 \mathcal A_p=\{X\in\F:X\cap\{i,j\}=\{p\}\}
 \quad (p=i,j),\qquad
 \mathcal B=\F\setminus(\mathcal A_i\cup\mathcal A_j).
\]
Take a new point $v\notin[n]$. For $p=i,j$, we define 
a paired compression as  
\[
 \F^{(p)}
 =C_{v,\tau}\bigl(\mathcal B\cup\mathcal A_p
 \cup\{X\cup\{v\}:X\in\mathcal A_p\}\bigr).
\]
Since $\tau\mathcal A_p$ is disjoint from
$\mathcal B\cup\mathcal A_p$, we have
$
 \F^{(p)}=\mathcal B\cup\mathcal A_p\cup\tau\mathcal A_p.
$

No member of $\mathcal A_i$ is comparable to a member of $\mathcal A_j$.
Hence, every chain in $\F$ lies in $\mathcal B\cup\mathcal A_i$ or in
$\mathcal B\cup\mathcal A_j$, and it lies in both if and only if it lies in
$\mathcal B$. Therefore,
\[
 c_k(\F)=c_k(\mathcal B\cup\mathcal A_i)
          +c_k(\mathcal B\cup\mathcal A_j)-c_k(\mathcal B),\qquad
 |\F|=|\mathcal B\cup\mathcal A_i|
       +|\mathcal B\cup\mathcal A_j|-|\mathcal B|.
\]
Subtracting $\lambda$ times the second identity from the
first gives
\[
 P(\F)=P(\mathcal B\cup\mathcal A_i)
      +P(\mathcal B\cup\mathcal A_j)-P(\mathcal B).
\]
The same argument applies to $\F^{(p)}$ with $\mathcal A_p$ and
$\tau\mathcal A_p$ in place of $\mathcal A_i$ and $\mathcal A_j$. Then 
\[
 P(\F^{(p)})
 =P(\mathcal B\cup\mathcal A_p)
   +P(\mathcal B\cup\tau\mathcal A_p)-P(\mathcal B)=2P(\mathcal B\cup\mathcal A_p)-P(\mathcal B).
\]
Summing over $p=i,j$ yields
\[
 P(\F^{(i)})+P(\F^{(j)})=2P(\F).
\]
In particular, if $\F$ minimizes $P$, then so do
$\F^{(i)}$ and $\F^{(j)}$.

Now let $\F$ minimize $P$ and suppose that
$\varnothing\ne\F\cap L_r\subsetneq L_r$ for some $r$.
Fix $R\in\F\cap L_r$ and order the sets $X\in L_r$ by
nondecreasing $|X\setminus R|$. Let $X$ be the first set
in this order that does not belong to $\F$. Choose
$i\in R\setminus X$ and $j\in X\setminus R$, and put
$\tau=(i\,j)$.

By the definition of $\F^{(i)}$, only sets $Y$ satisfying
$Y\cap\{i,j\}=\{j\}$ can be added to or removed from $\F$.
For every $Y\in L_r$ with $Y\cap\{i,j\}=\{j\}$, we have
$Y\in\F^{(i)}$ if and only if $\tau Y\in\F$.
Since $i\in R$ and $j\notin R$, we have
\[
 |\tau Y\setminus R|=|Y\setminus R|-1.
\]
Thus, $\tau Y$ precedes $Y$ in the above order. By the
choice of $X$, it follows that $\F^{(i)}$ contains $X$
and all the sets preceding $X$.

Keeping the order fixed and repeating this argument, we
obtain a family containing $L_r$ that still minimizes $P$.
Moreover, if $\F\cap L_s=\varnothing$ or $L_s$, then
$\F^{(i)}\cap L_s=\F\cap L_s$. Hence, applying the same
argument to each level in turn, we obtain a union of
levels minimizing $P$.

Among all unions of levels minimizing $P$, choose
$\mathcal U=\bigcup_{i\in I}L_i$ with $|I|$ minimum.
We claim that if $i\in I$ and $|j-n/2|<|i-n/2|$, then
$j\in I$.
Suppose otherwise. Choose $a\in I$ maximizing $|a-n/2|$.
Since taking complements preserves $P$, we may assume
that $a<n/2$ and hence $a=\min I$. Then some integer
strictly between $a$ and $n-a$ does not belong to $I$.
Let $b$ be the smallest such integer. Thus,
\[
 a<b<n-a
 \qquad\text{and}\qquad
 \{a+1,\ldots,b-1\}\subseteq I.
\]

Put $\mathcal H=\mathcal U\setminus L_a$. For $i=a,b$,
let $d_i$ denote the number of $k$-chains containing a
fixed $i$-set and having all other members in $\mathcal H$.
Since $\mathcal H$ is a union of levels, this number is
independent of the choice of the $i$-set. Every $k$-chain
in $\mathcal H\cup L_i$ either lies entirely in $\mathcal H$
or contains exactly one member of $L_i$. Hence,
\[
 c_k(\mathcal H\cup L_i)
 =c_k(\mathcal H)+\binom ni d_i,
 \qquad
 |\mathcal H\cup L_i|=|\mathcal H|+\binom ni.
\]
It follows that
$
 P(\mathcal H\cup L_i)-P(\mathcal H)
 =\binom ni(d_i-\lambda).
$
By the minimality of $|I|$, we have
\[
 \binom na(d_a-\lambda)
 =P(\mathcal U)-P(\mathcal H)<0,
\]
and hence $d_a<\lambda$. It suffices to show that $d_b\le d_a$. Indeed, if so,
then $d_b-\lambda\le d_a-\lambda<0$. Since $\binom nb>\binom na$,
we have
\[
 \begin{aligned}
 P(\mathcal H\cup L_b)
 &=P(\mathcal H)+\binom nb(d_b-\lambda)\le P(\mathcal H)+\binom nb(d_a-\lambda)\\
 &<P(\mathcal H)+\binom na(d_a-\lambda)=P(\mathcal H\cup L_a)=P(\mathcal U),
 \end{aligned}
\]
contrary to the minimality of $P(\mathcal U)$.

As $a+b<n$, fix disjoint sets $A\in L_a$ and $B\in L_b$.
We construct an injection from the $k$-chains in
$\mathcal H\cup\{B\}$ containing $B$ to those in
$\mathcal H\cup\{A\}$ containing $A$.

Let $\mathcal C$ be a $k$-chain in $\mathcal H\cup\{B\}$
containing $B$, and let $X$ be its smallest member.
Then $X\subseteq B$ and $|X|>a$. For $1\le i\le a$,
let $x_i$ and $y_i$ be the $i$th smallest elements of
$X$ and $A$, respectively. Put
\[
 \pi_X=(x_1\,y_1)\cdots(x_a\,y_a).
\]
We map $\mathcal C$ to
$\Phi(\mathcal C)=\{\phi_X(Y):Y\in\mathcal C\}$, where
\[
 \phi_X(Y)=
 \begin{cases}
 A\cup(Y\setminus X), & Y\subseteq B,\\
 \pi_X Y, & B\subsetneq Y.
 \end{cases}
\]

Let $Y,Y'\in\mathcal C$ with $Y\subsetneq Y'\subseteq B$.
Since $X\subseteq Y$ and $A\cap B=\varnothing$, we have
\[
 \phi_X(Y)=A\cup(Y\setminus X)
 \subsetneq A\cup(Y'\setminus X)=\phi_X(Y').
\]
Thus, the images of the members of $\mathcal C$ contained
in $B$ form a chain with smallest member $\phi_X(X)=A$
and largest member
\[
 Z=\phi_X(B)=A\cup(B\setminus X)
 \subsetneq A\cup(B\setminus\{x_1,\ldots,x_a\})
 =\pi_X B.
\]
As $|Z|=a+b-|X|<b$, all members of this chain other
than $A$ belong to
$L_{a+1}\cup\cdots\cup L_{b-1}\subseteq\mathcal H$.
The remaining members of $\mathcal C$ are mapped by $\pi_X$
to a chain properly containing $\pi_X B$.
Since $\pi_X$ preserves set sizes, these sets also belong
to $\mathcal H$. Thus, $\Phi(\mathcal C)$ is a $k$-chain
in $\mathcal H\cup\{A\}$ containing $A$.

To verify injectivity, observe that $Z$ is the largest
member of $\Phi(\mathcal C)$ of size less than $b$.
Since $A\cap B=\varnothing$ and $X\subseteq B$, we have
$
 B\setminus Z
 =B\setminus\bigl(A\cup(B\setminus X)\bigr)=X.
$
Thus, $Z$ uniquely determines $X$. As $A$ is fixed,
the $a$ smallest elements of $X$ determine $\pi_X$.
For each $W\in\Phi(\mathcal C)$,
its preimage is given by
\[
 \phi_X^{-1}(W)=
 \begin{cases}
 X\cup(W\setminus A), & |W|<b,\\
 \pi_X W, & |W|>b.
 \end{cases}
\]
Thus, $\Phi$ is injective, proving that $d_b\le d_a$.
This completes the proof of the claim.

Let $t=|\mathcal U|$. By the claim, $\mathcal U$ consists
of the $|I|$ levels closest to the middle. Since taking
complements interchanges $L_i$ and $L_{n-i}$, either
$\mathcal U$ or $\{U^c:U\in\mathcal U\}$ equals $\G_t$.
In either case, $\G_t$ minimizes $P$. Therefore, for every
$\F\subseteq 2^{[n]}$ with $|\F|=m$, we have
\[
 c_k(\F)-\lambda m
 =P(\F)\ge P(\G_t)\ge P(\G_m)
 =c_k(\G_m)-\lambda m,
\]
which completes the proof.
\end{proof}

\section*{Acknowledgments}
Yongtao Li was supported by the Postdoctoral Science
Foundation of China (No.~2026M793384), the Postdoctoral
Fellowship Program of China Postdoctoral Science
Foundation (No.~GZC20261656) and the National Natural
Science Foundation of China (No.~12601675).
During an early exploratory stage, the authors used
AI tools to brainstorm candidate proof strategies. The
authors wrote and verified all mathematical arguments and take
full responsibility for the content of this paper.


\begin{thebibliography}{99}

\bibitem{AK1999}
R. Ahlswede and L.H. Khachatrian, 
\emph{A pushing-pulling method: New proofs of intersection theorems}, 
Combinatorica 19 (1) (1999), 1--15. 

\bibitem{AK2005}
R. Ahlswede and L. H. Khachatrian, \emph{Katona's intersection theorem:
Four proofs}, Combinatorica 25 (2005), 105--110.

\bibitem{BLP2023}
J. Balogh, W. Linz and B. Patk\'os, \emph{On the sizes of
$t$-intersecting $k$-chain-free families}, Combin. Theory 3 (2023),
no.~2, Paper No.~13.

\bibitem{BW2018}
J. Balogh and A. Z. Wagner, \emph{Kleitman's conjecture about families of given size minimizing the number of $k$-chains}, Adv. Math. 330 (2018), 229--252.

\bibitem{CFW2026}
F. Chang, P. Frankl and J. Wang, 
\emph{Proving the optimality of the product construction for the intersection-union problem}, 
(2026), arXiv:2610.25049. 

\bibitem{DGS2015}
S. Das, W. Gan and B. Sudakov, \emph{Sperner's theorem and a problem of
Erd\H{o}s, Katona and Kleitman}, Combin. Probab. Comput. 24 (2015),
585--608. 

\bibitem{E1997}
K. Engel, \emph{Sperner Theory}, Encyclopedia Math. Appl. 65, Cambridge
Univ. Press, Cambridge, 1997.

\bibitem{E1945}
P. Erd\H{o}s, \emph{On a lemma of Littlewood and Offord}, Bull. Amer.
Math. Soc. 51 (1945), 898--902.

\bibitem{EKR1961}
P. Erd\H{o}s, C. Ko and R. Rado, \emph{Intersection theorems for systems
of finite sets}, Quart. J. Math. Oxford Ser. (2) 12 (1961), 313--320.

\bibitem{F1976}
P. Frankl, \emph{Generalizations of theorems of Katona and Milner},
Acta Math. Acad. Sci. Hungar. 27 (1976), 359--363.

\bibitem{F1990}
P. Frankl, \emph{Canonical antichains on the circle and applications},
SIAM J. Discrete Math. 3 (1990), 355--363.

\bibitem{F2017}
P. Frankl, \emph{A stability result for the Katona theorem}, J. Combin.
Theory Ser. B 122 (2017), 869--876.

\bibitem{Fra2017cpc} 
P. Frankl,  
\emph{A stability result for families with fixed diameter},  
Combin. Probab. Comput. 26 (2017), 506--516. 

\bibitem{F2021}
P. Frankl, \emph{Analogues of Milner's theorem for families without long
chains and of vector spaces}, European J. Combin. 93 (2021), 103279.

\bibitem{F2021b}
P. Frankl, \emph{Old and new applications of Katona's circle},
European J. Combin. 95 (2021), 103339.

\bibitem{FT2018}
P. Frankl and N. Tokushige, \emph{Extremal Problems for Finite Sets},
Student Mathematical Library 86, Amer. Math. Soc., Providence, RI,
2018.

\bibitem{FW2024}
P. Frankl and J. Wang, \emph{Intersecting families without unique
shadow}, Combin. Probab. Comput. 33 (2024), 91--109.

\bibitem{FW2025a}
P. Frankl and J. Wang, \emph{Intersecting families with large shadow
degree}, Acta Math. Hungar. 175 (2025), 411--421.

\bibitem{FW2026b}
P. Frankl and J. Wang, \emph{Intersection-union families}, J. Combin.
Theory Ser. A 217 (2026), 106100.

\bibitem{FW2026} 
P. Frankl and J. Wang, \emph{The overflow in the Katona theorem},
Combin. Theory 6 (2026), no.~2, Paper No.~7.

\bibitem{GLX2023}
J. Gao, H. Liu and Z. Xu, \emph{Stability through non-shadows},
Combinatorica 43 (2023), 1125--1137.

\bibitem{G2013}
D. Gerbner, \emph{Profile polytopes of some classes of families},
Combinatorica 33 (2013), 199--216.

\bibitem{GMT2017}
D. Gerbner, A. Methuku and C. Tompkins, \emph{Intersecting $P$-free
families}, J. Combin. Theory Ser. A 151 (2017), 61--83.

\bibitem{GK1976}
C. Greene and D. J. Kleitman, \emph{The structure of Sperner
$k$-families}, J. Combin. Theory Ser. A 20 (1976), 41--68.

\bibitem{H1935}
P. Hall, \emph{On representatives of subsets}, J. London Math. Soc. 10
(1935), 26--30.

\bibitem{HM1967}
A. J. W. Hilton and E. C. Milner, \emph{Some intersection theorems for
systems of finite sets}, Quart. J. Math. Oxford Ser. (2) 18 (1967),
369--384.

\bibitem{HKP2020}
H. Huang, O. Klurman and C. Pohoata, \emph{On subsets of the
hypercube with prescribed Hamming distances}, J. Combin. Theory Ser. A
171 (2020), 105156.

\bibitem{K1964}
G. O. H. Katona, \emph{Intersection theorems for systems of finite sets},
Acta Math. Acad. Sci. Hungar. 15 (1964), 329--337.

\bibitem{K1972}
G. O. H. Katona, \emph{A simple proof of the Erd\H{o}s--Chao Ko--Rado
theorem}, J. Combin. Theory Ser. B 13 (1972), 183--184.

\bibitem{K1998}
G. O. H. Katona, 
\emph{A simple proof of a theorem of Milner},
J. Combin. Theory Ser. A 83 (1998), 138--140.

\bibitem{K1966}
D. J. Kleitman, \emph{On a combinatorial conjecture of Erd\H{o}s}, J.
Combin. Theory 1 (1966), 209--214.

\bibitem{K1968}
D. J. Kleitman, \emph{A conjecture of Erd\H{o}s--Katona on commensurable
pairs among subsets of an $n$-set}, in: {Theory of Graphs}
(Proc. Colloq., Tihany, 1966), Academic Press, New York, 1968,
215--218.

\bibitem{LR2001}
E. Lehman and D. Ron, \emph{On disjoint chains of subsets}, J. Combin.
Theory Ser. A 94 (2001), 399--404.

\bibitem{LW2024}
Y. Li and B. Wu, \emph{Stabilities for non-uniform $t$-intersecting
families}, Electron. J. Combin. 31 (2024), no.~4, Paper No.~4.3.

\bibitem{L1966}
D. Lubell, \emph{A short proof of Sperner's lemma}, J. Combin. Theory 1
(1966), 299.

\bibitem{M1968}
E. C. Milner, \emph{A combinatorial theorem on systems of sets}, J.
London Math. Soc. 43 (1968), 204--206.

\bibitem{M1971}
L. Mirsky, \emph{A dual of Dilworth's decomposition theorem}, Amer.
Math. Monthly 78 (1971), 876--877.

\bibitem{O1955}
O. Ore, \emph{Graphs and matching theorems}, Duke Math. J. 22 (1955),
625--639.

\bibitem{R2012}
P. A. Russell, \emph{Compressions and probably intersecting families},
Combin. Probab. Comput. 21 (2012), 301--313.

\bibitem{S1979}
M. Saks, \emph{A short proof of the existence of $k$-saturated
partitions of partially ordered sets}, Adv. Math. 33 (1979), 207--211.

 \bibitem{S2019}
W. Samotij, \emph{Subsets of posets minimising the number of chains}, 
Trans. Amer. Math. Soc. 371 (2019), 7259--7274.

\bibitem{S1999}
 A. D. Scott,  \emph{Another simple proof of a theorem of Milner}, 
 J. Combin. Theory, Ser A 87 (1999), 379--380.
 

\bibitem{S1928}
E. Sperner, \emph{Ein Satz \"uber Untermengen einer endlichen Menge},
Math. Z. 27 (1928), 544--548.

\bibitem{W1977}
D. L. Wang, \emph{On systems of finite sets with constraints on
their unions and intersections}, J. Combin. Theory Ser. A 23 (1977),
344--348.

\bibitem{WFL2025}
Y. Wu, L. Feng and Y. Li, \emph{A result for hemi-bundled
cross-intersecting families}, Adv. in Appl. Math. 169 (2025), 102912.

\bibitem{WLWF2026}
Y. Wu, Y. Li, T. Wu and L. Feng, \emph{Non-uniform pairwise cross
$t$-intersecting families}, European J. Combin. 136 (2026), 104396.

\bibitem{WLFLY2027}
Y. Wu, Y. Li, L. Feng, J. Liu and G. Yu, \emph{Stabilities of the Kleitman
diameter theorem}, European J. Combin. 140 (2027), 104477.

\bibitem{WLFL2026}
Y. Wu, Z. Liu, L. Feng and Y. Li, \emph{Two results on set families:
sturdiness and intersection}, J. Combin. Theory Ser. A 220 (2026),
106153.


\bibitem{YZ2026}
J.-B. Yang and L. Zhang, \emph{Counterexamples to the
Balogh--Linz--Patk\'os conjecture}, (2026),
{arXiv:2607.03026}.


\end{thebibliography}
\end{document}